\documentclass[11pt,a4paper]{amsart}
\usepackage[T1]{fontenc}
\usepackage[utf8]{inputenc}
\usepackage[english]{babel}

\usepackage{amsmath}
\usepackage{amssymb}
\usepackage{amsthm}
\usepackage{amscd}
\usepackage{mathtools}
\usepackage{bm}
\usepackage{mathrsfs}

\usepackage{graphicx}
\usepackage{booktabs}
\usepackage{array}
\usepackage{enumitem}
\usepackage{float}
\usepackage{xcolor}
\usepackage{tcolorbox}

\usepackage{tikz}
\usetikzlibrary{arrows.meta,calc,positioning,patterns}

\usepackage{pgfplots}
\pgfplotsset{compat=1.17}
\usepgfplotslibrary{groupplots}

\graphicspath{{figures/}}

\usepackage{hyperref}
\usepackage[capitalize,nameinlink]{cleveref}

\theoremstyle{plain}
\newtheorem{theorem}{Theorem}[section]
\newtheorem{lemma}[theorem]{Lemma}
\newtheorem{proposition}[theorem]{Proposition}
\newtheorem{corollary}[theorem]{Corollary}

\theoremstyle{definition}
\newtheorem{definition}[theorem]{Definition}
\newtheorem{example}[theorem]{Example}
\newtheorem{problem}[theorem]{Problem}

\theoremstyle{remark}
\newtheorem{remark}[theorem]{Remark}

\crefname{problem}{Problem}{Problems}
\Crefname{problem}{Problem}{Problems}
\crefname{question}{Question}{Questions}
\Crefname{question}{Question}{Questions}
\crefname{assumption}{Assumption}{Assumptions}
\Crefname{assumption}{Assumption}{Assumptions}

\numberwithin{equation}{section}

\usepackage{etoolbox}

\makeatletter
\patchcmd{\emailauthor}
{}
    {}
    {}{}
\makeatother

\begin{document}
\title[\protect\shortstack{Exact Realization and Fiber Geometry of\\
Polynomial Neural Networks for $A_n$ and $D_n$ Singularities}]
{Exact Realization and Fiber Geometry of Polynomial Neural Networks for $A_n$ and $D_n$ Singularities}

\setlength{\headheight}{24pt}

\author{O. R. Akkol}
\address{ENS Paris-Saclay, Paris, France}
\email{oguzhan.akkol@ens-paris-saclay.fr}
\thanks{Corresponding author: O. R. Akkol}

\author{A. B. Softa}
\address{Universitat Politècnica de Catalunya, Barcelona, Spain}
\email{batuhan.softa@estudiantat.upc.edu}

\author{N. E. Şengezer}
\address{University of Luxembourg, Esch-sur-Alzette, Luxembourg}
\email{naki.sengezer.001@student.uni.lu}

\author{M. Tosun}
\address{Galatasaray University, Istanbul, Turkey}
\email{mtosun@gsu.edu.tr}


\begin{abstract}
We study $A_n$ and $D_n$ singularities using polynomial neural networks with monomial activations. We introduce \emph{Separated Polynomial Neural Networks} (sPNNs), whose independent branches realize the homogeneous components of a polynomial, yielding explicit representations of ADE singularities. For shallow homogeneous networks, we investigate realization fibers under the Waring map by computing its differential along distinguished block-structured strata associated with the homogenized $A_n$ and $D_n$ singularities. Modulo neuron-rescaling symmetries, we establish explicit formulas expressing the excess dimension as an affine function of the Milnor number. These results connect the geometry of realization fibers with classical singularity invariants and the structure of zero-loss sets in neural network optimization.
\end{abstract}

\maketitle

\setlength{\parskip}{0pt}
\setcounter{tocdepth}{1}

\section{Introduction}

\noindent The study of neural networks from an algebraic perspective provides new connections between classical algebraic geometry
and modern machine learning. Neural networks can be viewed as parametrized families of functions whose expressive power and optimization properties
are closely related to the geometry of their parameter spaces. Polynomial neural networks (PNNs), in which the activation
functions are polynomial, are well suited to this approach, since their realization maps are polynomial and their images and fibers can be studied using methods
from algebraic geometry. Understanding the structure of the families of polynomials realized by these networks and their parametrizations
is a central problem in neuro-algebraic geometry.  Recent work has made significant progress in this direction,
addressing various aspects of the problem, including expressivity \cite{kileel2019expressive, kubjas2024geometry},
identifiability \cite{marchetti2025invitation, shahverdi2026razor, usevich2025identifiability}, algebraic properties \cite{graziani2026exceptionalsingularitiespolynomialneuralYENİ}, and the role of activation functions and parameter symmetries \cite{finkel2024activation}. In this work, we approach expressivity from the perspective of a prescribed polynomial target.

\medskip

\noindent {Question on Exact Realization.} {\it Given a polynomial $f$ and a fixed network architecture,
does there exist a choice of network parameters for which the network output is exactly $f$}?

\noindent We study this question for the defining polynomials of ADE singularities, focusing on the $A_n$ and $D_n$ families. We consider two realization regimes. In the first, separated polynomial neural networks (sPNNs)
realize the homogeneous components of the target polynomial independently. In the second, homogeneous polynomial neural networks realize the homogenized target polynomial through Waring decompositions.

\medskip

\noindent Beyond the existence of exact realizations, we also study the geometry of the set of all such realizations.
Let $\Theta$ denote the network parameter space and $\mathcal N$ the corresponding neurovariety \cite{kubjas2024geometry, marchetti2025invitation}.
The realization map $\Phi:\Theta\longrightarrow\mathcal N$ associates each parameter vector $\theta$ with the
polynomial $N_\theta$ realized by the network. For a given polynomial $f\in\mathcal N$, the fiber $F_f=\Phi^{-1}(f)$ consists of all parameter vectors
that realize $f$. We call this set the \emph{realization fiber} of $f$. Its geometry may reflect certain algebraic properties
of the target polynomial. This leads to our second question:

\medskip

\noindent{Question on Singularity Detection.} {\it Can the geometry of the realization fiber $F_f$ determine algebraic invariants of the singularity defined by $f$}?

\noindent We answer this question for the $A_n$ and $D_n$ families by considering their homogenized normal forms.
Motivated by recent work on the geometry of deep monomial networks \cite{kohn2026monomial}, we study the differential of the realization map along
distinguished block-structured Waring strata. For both families, we show that the excess dimension along these strata is an affine function of the Milnor number. We obtain an explicit relationship between the geometry of realization fibers and a classical invariant of singularities. Since  realization fibers also arise as zero-loss sets for suitable loss functions, we study their local geometry in the framework of Singular Learning Theory \cite{watanabe2009algebraic, wei2023deep,lau2023local}. In particular, we investigate the relationship between
the differential of the realization map and the local real log canonical threshold (RLCT) near exact realizations.

\noindent The paper is organized as follows. In \Cref{sec:framework}, we introduce the notation, definitions and algebraic tools used throughout the paper. In \Cref{sec:realization-regimes}, we construct explicit realizations of the $A_n$ and $D_n$ families.
In \Cref{sec:An-stratum,section4}, we study the geometry of the $A_n$ Waring stratum and establish the excess dimension
formula using Terracini's lemma and apolarity. In \Cref{Dn-regime}, we extend the analysis to the $D_n$ family. In \Cref{sec:SLT}, we investigate the local geometry of
realization fibers in the context of zero-loss sets and Singular Learning Theory. In \Cref{sec:discussion}, we discuss the implications of
our results and formulate open problems. In the appendix (\Cref{sec:appendix}), we present some computations performed with Macaulay2 \cite{macaulay2}.

\section{Algebraic-Geometric Framework}\label{sec:framework}

\noindent
We first consider shallow homogeneous polynomial neural networks, that is, networks with a single hidden layer
and homogeneous polynomial outputs.

\medskip

\noindent Throughout this work, $\mathcal A$ will denote a polynomial neural network architecture with $N$ inputs, one output
and parameter space $\Theta_{\mathcal A}$. The associated realization map is $\Phi_{\mathcal A}:\Theta_{\mathcal A} \longrightarrow\mathcal P=\mathbb C[x_1,\ldots,x_N]$ defined as $\theta\longmapsto N_\theta$. Since $\mathcal A$ is fixed, there exists a degree bound $d=d(\mathcal A)$ such that
\[
\operatorname{im}\Phi_{\mathcal A} \subseteq\mathcal P_{\leq d}=\mathbb C[x_1,\ldots,x_N]_{\leq d}
\]
The \emph{neurovariety} of $\mathcal A$ is the Zariski closure of the image $\mathcal N_{\mathcal A}=\overline{\operatorname{im}\Phi_{\mathcal A}}^{\,\mathrm{Zar}}$ in $\mathcal P_{\leq d}$. The realization fiber $F_f=\Phi_{\mathcal A}^{-1}(f)$ is nonempty if and only if $f\in\operatorname{im}\Phi_{\mathcal A}$.
In particular, membership in the neurovariety $\mathcal N_{\mathcal A}$ does not necessarily imply the existence of an exact realization.
A necessary condition for the exact realization of $f$ is $\deg f\leq d(\mathcal A)$. For shallow networks, a degree bound is given by
the following proposition.

\begin{proposition}\label{degree-cap}
Consider a shallow polynomial neural network with activation functions of degrees $d_1,\ldots,d_w$
in its hidden layer and a linear output layer. Every polynomial realized by the network has degree
at most $d=\max_{1\leq i\leq w}d_i$.
\end{proposition}

\begin{proof}
Each hidden neuron applies a polynomial activation of degree $d_i$ to an affine function of the input,
producing a polynomial of degree at most $d_i$. Since the output is a linear combination of these polynomials, its degree is at most
$\max_{1\leq i\leq w}d_i$.
\end{proof}

\noindent The condition $\deg(f)\leq d$ is, in general, not sufficient
for exact realization. We now consider the defining polynomials of ADE singularities.
These are simple isolated hypersurface singularities whose
classification corresponds to the ADE Dynkin diagrams
\cite{DuVal1934,Arnold1972,tosun2005ADE}.
For the combinatorial aspects of rational surface singularities, we refer to \cite{leTosun2004}.
Up to analytic equivalence and stabilization by nondegenerate
quadratic forms, their normal forms in three variables are

{\tiny
\[ 
\begin{array}{c|lc}
\text{Type} & \text{Normal form} \\
\hline
A_n & z^{n+1}-xy \qquad  \quad n\geq 1\\
D_n & x^2+y^2z+z^{n-1} \quad  n\geq 4\\
E_6 & x^2+y^3+z^4       \\
E_7 & x^2+y^3+yz^3      \\
E_8 & x^2+y^3+z^5      
\end{array}
\]

}
\noindent All these polynomials are weighted homogeneous, that is, for each such polynomial $f$, there exist positive integer
weights $w_1,w_2,w_3$ and a positive integer $D$ such that  $f(t^{w_1}x,t^{w_2}y,t^{w_3}z)=t^D f(x,y,z)$. This property plays an important role to compute the classical invariants of isolated hypersurface singularities. Let $f\in\mathcal O_m=\mathbb C\{x_1,\ldots,x_m\}$
define an isolated hypersurface singularity at the origin. Let   $ J_f= (\partial_{x_1}f,\ldots,\partial_{x_m}f)\subseteq\mathcal O_m$
be the Jacobian ideal of $f$. The Milnor algebra and the Tjurina algebra of $f$ are 
\[
M_f=\frac{\mathcal O_m}{J_f},\qquad T_f=\frac{\mathcal O_m}{(f)+J_f}
\]
respectively. Their dimensions $\mu(f)=\dim_{\mathbb C}M_f$ and $\tau(f)=\dim_{\mathbb C}T_f$ are called the Milnor number and the Tjurina number, respectively. The Milnor number is the number of independent vanishing cycles in the Milnor fiber and thus describes the topology
of the singularity \cite{Milnor}. The Tjurina number, on the other hand, is the dimension of the space of first-order deformations of the
hypersurface singularity \cite{tjurina}.   Since the Tjurina algebra is a quotient of the Milnor algebra, one has $\tau(f)\leq\mu(f)$.  
If $f$ is weighted homogeneous, the weighted Euler identity gives $f\in J_f$, and consequently $\tau(f)=\mu(f)$. 
The values of these two invariants for ADE singularities are
{
\tiny 
\[
\begin{array}{c|ccccc}
\text{Type} & A_n & D_n & E_6 & E_7 & E_8\\
\hline
\mu & n & n & 6 & 7 & 8\\
\tau & n & n & 6 & 7 & 8
\end{array}
\]
}
Note that the index in the ADE notation coincides with both the Milnor and Tjurina numbers of the corresponding
singularity. We now turn to their realization by shallow homogeneous networks. This amounts to expressing their homogenizations as sums of powers of linear forms. We begin by recalling the algebraic framework for such decompositions. Let $V$ be a complex vector space of dimension $n+1$. Let $S=\operatorname{Sym}(V^\vee)=\mathbb C[x_0,\ldots,x_n]$ be the polynomial ring and $T=\operatorname{Sym}(V)=\mathbb C[\partial_0,\ldots,\partial_n]$ the ring of differential operators acting on $S$ by differentiation. 

\begin{definition} The Waring rank of a homogeneous polynomial $f\in S_d$, denoted by $\operatorname{rk}_W(f)$, is the smallest integer $r$ such that
\[
f=\sum_{i=1}^r c_i\ell_i^d, \qquad c_i\in\mathbb C^*,\quad \ell_i\in V^\vee
\]
Such an expression is called a Waring decomposition of $f$. 
\end{definition}

\noindent To study these decompositions, we use their characterization in terms of ideals in $T$ provided by the theory of apolarity. The \emph{apolar ideal} of $f$ is the homogeneous ideal
\[
f^\perp=\operatorname{Ann}_T(f)=\{D\in T\mid D\cdot f=0\}
\]
If $\operatorname{rk}_W(f)=r$, the minimal Waring decompositions of $f$ correspond to reduced subschemes of length $r$,
$Z=\{[\ell_1],\ldots,[\ell_r]\}\subset\mathbb P(V^\vee)$,
such that $f=\sum_{i=1}^r c_i\ell_i^d$ for some $c_i\in\mathbb C^*$.
By the Apolarity Lemma \cite{iarrobino1999powers,CarliniCatalisanoGeramita}, these are precisely
the reduced subschemes of length $r$ satisfying
$I_Z\subseteq f^\perp$, where $I_Z\subset T$ is the
homogeneous ideal of $Z$. Apolarity relates Waring decompositions to configurations of points in projective space and the realization map allows us to study these decompositions in the network parameter space. The kernel of its differential gives
the Zariski tangent space to the corresponding realization fiber. We first describe the image of the differential.

\begin{lemma}\label{terracini-diff} Let $\theta=((a_i,\ell_i))_{i=1}^w\in\Theta_{d,w}$
be a parameter point with $a_i\neq 0$ for all $i$. Then we have 
$$
\operatorname{im}(d\Phi_{d,w})_\theta =\sum_{i=1}^w\ell_i^{d-1}V^\vee $$
where $\ell_i^{d-1}V^\vee =\{\ell_i^{d-1}m\mid m\in V^\vee\}$.
\end{lemma}

\begin{proof}
Differentiating the realization map $\Phi_{d,w}(\theta)=\sum_{i=1}^w a_i\ell_i^d$ at $\theta$ in the direction $(b_i,m_i)_{i=1}^w$, we obtain
\[
(d\Phi_{d,w})_\theta\bigl((b_i,m_i)_{i=1}^w\bigr)=\sum_{i=1}^w\ell_i^{d-1}(b_i\ell_i+d\,a_i m_i)
\]
Hence, the image of the differential is contained in $\sum_{i=1}^w\ell_i^{d-1}V^\vee$. Conversely, since $a_i\neq 0$ for all $i$, setting $b_i=0$
and letting the $m_i$ vary independently in $V^\vee$ shows that the image contains
$\sum_{i=1}^w\ell_i^{d-1}V^\vee$.
\end{proof}

\section{Two Realization Regimes}\label{sec:realization-regimes}

\noindent By a \emph{realization regime}, we mean a choice of
network architecture together with the representation of the target polynomial and the structural constraints,
if any, imposed on the network parameters. We consider two complementary realization regimes.  In the first regime, we decompose the target polynomial into homogeneous components, each realized by an
independent network branch whose activation degree matches the degree of that component. The branch outputs
are then combined linearly to recover the original polynomial. We call this architecture a
\emph{Separated Polynomial Neural Network} (sPNN). The separation into branches allows us to construct
explicit realizations using classical polarization identities. In the second regime, we work with homogeneous target
polynomials and consider bias-free shallow networks with a common monomial activation. Exact realization in this setting reduces to finding a Waring decomposition of the target polynomial. 

\subsection{First Regime: Separated Polynomial Neural Networks}  We consider a separated polynomial neural network (sPNN) consisting of $B\geq 1$ parallel branches, each of which is a shallow homogeneous polynomial neural network.
The output of the network is obtained by summing the outputs of the individual branches. Let $V$ be a finite-dimensional complex vector space.
For each $b=1,\ldots,B$, we fix an activation degree $d_b\geq 1$, a width $w_b\geq 1$ and a linear subspace
$V_b^\vee\subseteq V^\vee$. The parameter space of the $b$-th branch is $ \Theta_b=(\mathbb C\times V_b^\vee)^{w_b}.$ For a parameter point $\theta_b=((a_{b,i},\ell_{b,i}))_{i=1}^{w_b} \in\Theta_b$, the corresponding branch realizes the homogeneous
polynomial
\[
N_{\theta_b}^{(b)}=\sum_{i=1}^{w_b}a_{b,i}\ell_{b,i}^{d_b}\in\operatorname{Sym}^{d_b}(V_b^\vee)
\]
Its realization map is  given by $\Phi_b:\Theta_b \longrightarrow\operatorname{Sym}^{d_b}(V_b^\vee)$ with $\theta_b\longmapsto N_{\theta_b}^{(b)}$.  The separated architecture associated with the data $\{(d_b,w_b,V_b^\vee)\}_{b=1}^B$ has parameter space
\[
\Theta_{\mathrm{sep}}=\prod_{b=1}^B\Theta_b
\]
For $\theta=(\theta_1,\ldots,\theta_B) \in\Theta_{\mathrm{sep}}$, the polynomial realized
by the network is
\[
N_\theta=\sum_{b=1}^B N_{\theta_b}^{(b)}=\sum_{b=1}^B\sum_{i=1}^{w_b}a_{b,i}\ell_{b,i}^{d_b}
\]
The corresponding realization map is $\Phi_{\mathrm{sep}}:\Theta_{\mathrm{sep}}\longrightarrow\operatorname{Sym}(V^\vee)$,
$\theta\longmapsto N_\theta$, and the total width of the network is $w=\sum_{b=1}^B w_b$. The separated architecture offers two degrees of flexibility: the activation degree $d_b$ determines the homogeneous degree of the branch output and the subspace $V_b^\vee$ restricts the linear forms available within that branch. Both may vary across branches and can be adapted to the algebraic structure of the target polynomial. In particular, distinct branches may share the same activation degree and involve different subspaces of linear forms. 

\begin{proposition}\label{spnn-realization}
Let $f=\sum_{b=1}^B f_b$ where $f_b\in\operatorname{Sym}^{d_b}(V_b^\vee)$.
Suppose that each $f_b$ admits a Waring decomposition of the form
\[
f_b=\sum_{i=1}^{w_b}a_{b,i}\ell_{b,i}^{d_b}, \qquad a_{b,i}\in\mathbb C,\quad \ell_{b,i}\in V_b^\vee
\]
Then the polynomial $f$ is exactly realizable by the sPNN associated with the data  $\{(d_b, w_b, V_b^\vee)\}_{b=1}^B$.
\end{proposition}

\begin{proof}
For each $b$, let $\theta_b=((a_{b,i},\ell_{b,i}))_{i=1}^{w_b}\in\Theta_b$
be the parameter point corresponding to the given Waring decomposition of $f_b$.
Then $\theta=(\theta_1,\ldots,\theta_B)\in\Theta_{\mathrm{sep}}$ satisfies 
\[\Phi_{\mathrm{sep}}(\theta)=\sum_{b=1}^B\Phi_b(\theta_b)=\sum_{b=1}^B f_b=f
\]
\end{proof}

\noindent So it suffices to find a Waring decomposition of each component $f_b$. The resulting branch widths provide
upper bounds for the widths required for exact realization and need not be minimal.

\medskip

\noindent{\bf Separated Realizations of $A_n$ and $D_n$ singularities.} Using elementary polarization identities and
\Cref{spnn-realization}, we construct exact sPNN realizations of the affine defining polynomials of the $A_n$ and $D_n$
singularities.
\medskip

\noindent\textbf{The $A_n$ family.} For $n\geq 1$, consider $A_n(x,y,z)=z^{n+1}-xy$. The two terms can be realized independently by branches of activation degrees $2$ and $n+1$, with linear forms in $\operatorname{Span}_{\mathbb C}\{x,y\}$ and $\operatorname{Span}_{\mathbb C}\{z\}$, respectively.

\begin{proposition}\label{spnn-An-realization}
For every $n\geq 1$, the polynomial $A_n(x,y,z)$ admits an exact sPNN realization of total width $3$
with two branches specified by
\[
\begin{aligned}
d_1&=2,   & w_1&=2, & V_1^\vee&=\operatorname{Span}_{\mathbb C}\{x,y\},\\
d_2&=n+1, & w_2&=1, & V_2^\vee&=\operatorname{Span}_{\mathbb C}\{z\}
\end{aligned}
\]
\end{proposition}

\begin{proof}
By the polarization identity $-xy=-\frac14(x+y)^2+\frac14(x-y)^2$ we obtain
\[
A_n(x,y,z)=-\frac14(x+y)^2+\frac14(x-y)^2+z^{n+1}
\]
The assertion follows from \Cref{spnn-realization} with branch widths $2$ and $1$, respectively.
For $n=1$, both branches have activation degree $2$ but are distinguished by their subspaces of linear forms.
\end{proof}

\noindent\textbf{The $D_n$ family.} For $n\geq 4$, consider the polynomial $D_n(x,y,z)=x^2+y^2z+z^{n-1}$.

\begin{proposition}\label{spnn-Dn-realization} For every $n\geq 5$, the polynomial $D_n(x,y,z)$ admits
an exact sPNN realization of total width $5$ with three branches given by
\[
\begin{aligned}
d_1&=2,   & w_1&=1, &
V_1^\vee&=\operatorname{Span}_{\mathbb C}\{x\}\\
d_2&=3,   & w_2&=3, &
V_2^\vee&=\operatorname{Span}_{\mathbb C}\{y,z\}\\
d_3&=n-1, & w_3&=1, &
V_3^\vee&=\operatorname{Span}_{\mathbb C}\{z\}
\end{aligned}
\]
\end{proposition}

\begin{proof}
By the polarization identity $y^2z=\frac16(z+y)^3+\frac16(z-y)^3-\frac13z^3$ we obtain
\[
D_n(x,y,z)=x^2+\frac16(z+y)^3+\frac16(z-y)^3-\frac13z^3+z^{n-1}
\]
The assertion follows from \Cref{spnn-realization} with branch widths $1$, $3$ and $1$, respectively.
\end{proof}

\begin{remark}\label{remark:2.7}
For $n=4$, the terms $y^2z$ and $z^3$ have the same
degree and can be realized within a single cubic branch.
Indeed,
\[
y^2z+z^3=\frac12\left(z+\frac{y}{\sqrt{3}}\right)^3+\frac12\left(z-\frac{y}{\sqrt{3}}\right)^3
\]
Thus, $D_4$ admits an exact sPNN realization of total width $3$ with two branches of widths $1$ and $2$.
\end{remark}

\noindent Both families admit exact separated realizations of uniformly bounded width. We next study
the geometry of their realization fibers.

\medskip

\noindent\textbf{Factorization of Realization Fibers.} When the activation degrees are pairwise distinct, the
uniqueness of the homogeneous decomposition yields the following factorization.

\begin{proposition}\label{spnn-fiber-factorization}
Let $\Phi_{\mathrm{sep}}$ be the realization map of an sPNN with pairwise distinct activation degrees $d_1,\ldots,d_B$.
For $f=\sum_{b=1}^B f_b$ where $f_b\in\operatorname{Sym}^{d_b}(V_b^\vee)$, we have
\[
\mathcal F_f^{\mathrm{sep}}=\Phi_{\mathrm{sep}}^{-1}(f)=\prod_{b=1}^B\Phi_b^{-1}(f_b).
\]
\end{proposition}

\begin{proof}
Let $\theta=(\theta_1,\ldots,\theta_B)\in\Theta_{\mathrm{sep}}$. Since $\Phi_b(\theta_b)$ is homogeneous of degree $d_b$ the uniqueness of the homogeneous decomposition implies
\[
\Phi_{\mathrm{sep}}(\theta)=f\quad\Longleftrightarrow\quad \Phi_b(\theta_b)=f_b
\quad\text{for all } b=1,\ldots,B
\]
The assertion follows.
\end{proof}

\noindent Applying \Cref{spnn-fiber-factorization} to the realizations constructed in
\Cref{spnn-An-realization,spnn-Dn-realization}, we obtain
\[
\mathcal F_{A_n}^{\mathrm{sep}}=\Phi_1^{-1}(-xy)\times\Phi_2^{-1}(z^{n+1}),\qquad n\geq 2
\]
and
\[
\mathcal F_{D_n}^{\mathrm{sep}}=\Phi_1^{-1}(x^2)\times\Phi_2^{-1}(y^2z)\times\Phi_3^{-1}(z^{n-1}),
\qquad n\geq 5
\]

\noindent In both cases, the realization fiber decomposes as a product of independent branch fibers. We now turn
to a second realization regime where all neurons contribute to the same space of homogeneous polynomials allowing to study their interactions.

\subsection{Second Regime: Homogeneous Polynomial Neural Networks} Let $f\in\operatorname{Sym}(V^\vee)$ be a polynomial of degree $d$ with homogeneous decomposition $f=f_0+f_1+\cdots+f_d$ with $f_k\in\operatorname{Sym}^k(V^\vee)$. The degree-$d$ homogenization of $f$ is 
\[
f^{\mathrm h}(s,\mathbf{x})=\sum_{k=0}^d s^{d-k}f_k(\mathbf{x})
\]
Setting $\widetilde V^\vee=\mathbb C s\oplus V^\vee$, we have
$f^{\mathrm h}\in\operatorname{Sym}^d(\widetilde V^\vee)$. Throughout this regime, we treat $s$ as an independent input variable. The original affine polynomial is recovered by
dehomogenization $f^{\mathrm h}(1,\mathbf{x})=f(\mathbf{x})$.

\medskip

\noindent For simplicity, we will write $V$ for $\widetilde V$. We consider the homogeneous polynomial neural
network introduced in the preceding section with activation $\sigma(t)=t^d$, parameter space
$\Theta_{d,w}=(\mathbb C\times V^\vee)^w$ and realization map
\[
\Phi_{d,w}\colon\Theta_{d,w}\longrightarrow \operatorname{Sym}^d(V^\vee),\qquad
\theta\longmapsto\sum_{i=1}^w a_i\ell_i^d
\]
The tangent contributions of individual neurons may have nontrivial intersections, which play a central role
in the geometry of realization fibers.

\noindent\textbf{Rescaling Symmetry.} The homogeneity of the activation function induces a natural
action of the algebraic torus $T_w=(\mathbb C^\times)^w$ on $\Theta_{d,w}$. For $\lambda=(\lambda_1,\ldots,\lambda_w) \in T_w$ and $\theta=((a_i,\ell_i))_{i=1}^w\in\Theta_{d,w}$, define
\[
\lambda\cdot\theta =\bigl((\lambda_i^{-d}a_i,\lambda_i\ell_i)\bigr)_{i=1}^w
\]

\begin{proposition}\label{neuron-rescaling}
The realization map $\Phi_{d,w}$ is invariant under the action of $T_w$, that is,
\[
\Phi_{d,w}(\lambda\cdot\theta)=\Phi_{d,w}(\theta)
\qquad\text{for all }\lambda\in T_w,\; \theta\in\Theta_{d,w}
\]
Hence, each realization fiber $\mathcal F_f^{(d,w)}=\Phi_{d,w}^{-1}(f)$ is $T_w$-invariant.
\end{proposition}

\begin{proof} By definition, we have 
\[
\Phi_{d,w}(\lambda\cdot\theta)=\sum_{i=1}^w(\lambda_i^{-d}a_i)(\lambda_i\ell_i)^d
=\sum_{i=1}^w a_i\ell_i^d=\Phi_{d,w}(\theta)
\]
\end{proof}

\begin{remark} Assume that $\ell_i\neq 0$ for all $i=1,\ldots,w$. Then the action of $T_w$ is free at $\theta$, and the orbit
$T_w\cdot\theta$ has dimension $w$. By \Cref{neuron-rescaling}, this orbit is contained in the realization fiber through
$\theta$. Hence we have 
\[
T_\theta(T_w\cdot\theta)\subseteq\ker(d\Phi_{d,w})_\theta, \qquad
\dim\ker(d\Phi_{d,w})_\theta\geq w
\]
These $w$ tangent directions are intrinsic to the parametrization and occur for every target polynomial.
We shall distinguish them from the additional kernel directions that depend on the target polynomial and
the choice of its realization.
\end{remark}

\noindent\textbf{The Waring Formulation.} In the homogeneous regime, exact realization is equivalent
to expressing the target polynomial as a sum of $d$-th powers of linear forms. Over $\mathbb C$, every coefficient
$a_i$ admits a $d$-th root, so that
\[
a_i\ell_i^d=(a_i^{1/d}\ell_i)^d
\]
Thus, weighted and unweighted Waring decompositions yield the same notion of rank. We retain the output coefficients
$a_i$ to make the neuron-rescaling symmetry explicit.

\begin{definition}\label{waring-certificate} Let $f\in\operatorname{Sym}^d(V^\vee)$. A parameter point
$\theta=((a_i,\ell_i))_{i=1}^w\in\Theta_{d,w}$ satisfying $\Phi_{d,w}(\theta)=f$ is called a Waring realization
of $f$ of width $w$. Such a realization is minimal if $w=\operatorname{rk}_W(f)$.
\end{definition}

\begin{proposition}\label{waring-rank-realization}
A homogeneous polynomial $f\in\operatorname{Sym}^d(V^\vee)$ admits an exact realization by a homogeneous polynomial neural network of width $w$ with activation $\sigma(t)=t^d$
if and only if $\operatorname{rk}_W(f)\leq w$. In particular, for $f\neq 0$, the minimal realization width is
$W_{\min}(f)=\operatorname{rk}_W(f)$. 
\end{proposition}

\begin{proof} If $f=\Phi_{d,w}(\theta)$ for some $\theta\in\Theta_{d,w}$,
then we have $f=\sum_{i=1}^w a_i\ell_i^d$ is a Waring decomposition with at most $w$ nonzero summands.
Conversely, a Waring decomposition of length $r\leq w$ defines a realization of width $w$ by adjoining $w-r$
neurons with zero output coefficients.
\end{proof}

\noindent\textbf{The Neurovariety and Secant Varieties.} Let $X_d=\nu_d\bigl(\mathbb P(V^\vee)\bigr)
\subseteq\mathbb P\bigl(\operatorname{Sym}^d(V^\vee)\bigr)$ be the Veronese variety of $d$-th powers of linear forms.
Its $w$-th secant variety $\sigma_w(X_d)$ is the Zariski closure of the union of the projective linear spans of
$w$ points of $X_d$. By \Cref{waring-rank-realization}, the neurovariety
\[
\mathcal N_{d,w}=\overline{\operatorname{im}\Phi_{d,w}}^{\,\mathrm{Zar}}
\]
is the affine cone over $\sigma_w(X_d)$. Hence, $\operatorname{im}\Phi_{d,w}$ consists of polynomials
of Waring rank at most $w$ and $\mathcal N_{d,w}$ consists of polynomials of border Waring rank at most $w$. The Waring rank determines the minimal realization width but does not determine the local geometry of the
realization fiber. Indeed, by \Cref{terracini-diff}, for any $\theta=((a_i,\ell_i))_{i=1}^w$ with $a_i\neq 0$ for all $i$,
we have
\[
\operatorname{im}(d\Phi_{d,w})_\theta =\sum_{i=1}^w\ell_i^{d-1}V^\vee
\]
Hence, the rank of the differential is determined by the relative positions of the tangent spaces
$\ell_i^{d-1}V^\vee$.

\section{Homogeneous Realizations of the \texorpdfstring{$A_n$}{An} Family}

\subsection{Minimal Width and Explicit Waring Decompositions}
 For $n\geq 2$, the degree-$(n+1)$ homogenization
of the affine defining polynomial of the $A_n$ singularity is
\[
f_n:=A_n^{\mathrm h}(s,x,y,z)=z^{n+1}-s^{n-1}xy\in\mathbb C[s,x,y,z]_{n+1}
\]

\begin{theorem}\label{An-minimal-width} For every $n\geq 2$, the complex Waring rank and the
minimal realization width of $f_n$ are given by $\operatorname{rk}_W(f_n)=W_{\min}(f_n)=2n+1$.
\end{theorem}

\begin{proof}
Since the monomials $z^{n+1}$ and $s^{n-1}xy$ involve disjoint sets of variables, Waring rank additivity
for coprime monomials and the monomial rank formula \cite{CarliniCatalisanoGeramita} yield
\[\operatorname{rk}_W(f_n)=\operatorname{rk}_W(z^{n+1})  +\operatorname{rk}_W(s^{n-1}xy)=1+\frac{n\cdot 2\cdot 2}{2}=2n+1
\]
The equality $W_{\min}(f_n)=2n+1$ follows from \Cref{waring-rank-realization}.
\end{proof}

\noindent To construct explicit minimal Waring decompositions of $f_n$, set $u=x+y$ and $u'=x-y$. The polarization identity $xy=\frac14(u^2-{u'}^2)$ yields the block decomposition
\[
f_n=\underbrace{z^{n+1}}_{B_z}+\underbrace{\left(-\frac14s^{n-1}u^2\right)}_{B_-}
+\underbrace{\frac14s^{n-1}{u'}^2}_{B_+}
\]
Thus, $f_n$ consists of a pure-power block and two binary monomial blocks.

\begin{proposition}\label{An-explicit-decomposition}
Let $n\geq 2$ and let $\zeta$ be a primitive $n$-th root of unity. Then

\begin{equation}\label{An-Waring-decomposition}
\begin{aligned}
f_n={}&z^{n+1}
-\frac{1}{4n\binom{n+1}{2}}\sum_{j=0}^{n-1}
\zeta^{-2j}(s+\zeta^j u)^{n+1}\\
&+\frac{1}{4n\binom{n+1}{2}}\sum_{j=0}^{n-1}
\zeta^{-2j}(s+\zeta^j u')^{n+1}
\end{aligned}
\end{equation}
is a minimal Waring decomposition of $f_n$ of length $2n+1$.
\end{proposition}

\begin{proof} By the binomial formula, we have
 \[{\tiny
\sum_{j=0}^{n-1}\zeta^{-2j}\bigl((s+\zeta^j u)^{n+1}-(s+\zeta^j u')^{n+1}\bigr)=
\sum_{k=1}^{n+1}\binom{n+1}{k}s^{n+1-k}(u^k-{u'}^k)\sum_{j=0}^{n-1}\zeta^{j(k-2)}}
\]
Since we have 
\[
\sum_{j=0}^{n-1}\zeta^{j(k-2)}=\begin{cases}
n, & k\equiv 2\pmod n\\
0, & \text{otherwise}
\end{cases}
\]
and $k=2$ is the only integer in $\{1,\ldots,n+1\}$ satisfying this congruence for $n\geq 2$, it follows that
\[
\sum_{j=0}^{n-1}\zeta^{-2j}\bigl((s+\zeta^j u)^{n+1}-(s+\zeta^j u')^{n+1}\bigr)=n\binom{n+1}{2}s^{n-1}(u^2-{u'}^2)
\]
Substituting into the block decomposition of $f_n$ gives \eqref{An-Waring-decomposition}.
Minimality follows from \Cref{An-minimal-width}.
\end{proof}

\noindent Let $\theta_n\in\mathcal F_{f_n}$ denote the parameter point corresponding to
\eqref{An-Waring-decomposition}. We group its linear forms into three blocks:
\[
\mathcal L_z=\{z\},\qquad \mathcal L_-=\{s+\zeta^j u\mid 0\leq j<n\},\qquad
\mathcal L_+=\{s+\zeta^j u'\mid 0\leq j<n\}
\]

\subsection{The Block-Structured Waring Stratum}
\label{sec:An-stratum}  We now consider a family of minimal Waring
decompositions of $f_n$ obtained by varying the coefficients and linear forms in the two binary blocks of
\eqref{An-Waring-decomposition}. For $n=2$, these blocks contain additional multiples of $s^3$ that cancel in their
sum. Motivated by this observation, we introduce a coupling parameter $\gamma\in\mathbb C$ for all $n\geq 2$.

\begin{definition} For $n\geq 2$, the \emph{block-structured Waring stratum} $\mathcal W_{f_n}\subseteq\mathcal F_{f_n}$
consists of parameter points that, up to neuron permutation and rescaling, admit a representative with the following
three blocks:
\begin{itemize}[leftmargin=1cm]
\item one neuron realizing $z^{n+1}$,
\item $n$ neurons with parameters $(c_k,s+t_ku)$, $k=1,\ldots,n$,
\item $n$ neurons with parameters $(c_k',s+t_k'u')$, $k=1,\ldots,n$.
\end{itemize}

\noindent The two binary blocks satisfy
\begin{equation}\label{block-stratum}
\begin{aligned}
\sum_{k=1}^{n}c_k(s+t_ku)^{n+1}&=-\frac14s^{n-1}u^2+\gamma s^{n+1}\\
\sum_{k=1}^{n}c_k'(s+t_k'u')^{n+1}&=\frac14s^{n-1}{u'}^2-\gamma s^{n+1}
\end{aligned}
\end{equation}
for some $\gamma\in\mathbb C$, where the nodes are nonzero
and pairwise distinct within each block.
\end{definition}

\noindent The decomposition \eqref{An-Waring-decomposition}
shows that $\mathcal W_{f_n}$ is nonempty for every $n\geq 2$. The corresponding nodes are
$t_k=t_k'=\zeta^{k-1}$, $k=1,\ldots,n$ with $\gamma=0$ for $n\geq 3$ and $\gamma=-1/12$ for $n=2$.
By \Cref{An-minimal-width}, every point of $\mathcal W_{f_n}$ is a minimal realization of $f_n$.
In particular, all output coefficients are nonzero since otherwise a neuron could be removed without
changing the realized polynomial. We next characterize the node configurations for which \eqref{block-stratum} admits a solution in
the output coefficients.

\subsection{Admissible Node Configurations}

\noindent We first consider a single binary block. Let $t=(t_1,\ldots,t_n)\in(\mathbb C^\times)^n$
be a configuration of pairwise distinct nodes and let
\[
p_t(T)=\prod_{k=1}^n(T-t_k)=\sum_{j=0}^n(-1)^j e_j(t)T^{n-j}
\]
be the associated monic polynomial, where $e_j(t)$ denotes the $j$-th elementary symmetric polynomial
in the nodes and $e_0(t)=1$. 

\begin{definition} A configuration $t=(t_1,\ldots,t_n)$ of pairwise distinct nonzero nodes is called \emph{admissible}
if there exist coefficients $c_1,\ldots,c_n\in\mathbb C$
and a scalar $\gamma\in\mathbb C$ such that
\begin{equation}\label{admissible-block}
\sum_{k=1}^n c_k(s+t_ku)^{n+1}
=-\frac14s^{n-1}u^2+\gamma s^{n+1}
\end{equation}
\end{definition}

\begin{lemma}\label{admissible-nodes}
Let $n\geq 2$ and let $t_1,\ldots,t_n\in\mathbb C^\times$ be pairwise distinct. Then $t=(t_1,\ldots,t_n)$ is
admissible if and only if $e_{n-1}(t)=0$. In this case, the nodes uniquely determine the coefficients
$c_1,\ldots,c_n$ and the coupling parameter $\gamma$.
\end{lemma}

\begin{proof} Set $a=-\frac{1}{4\binom{n+1}{2}}$ and $m_j=\sum_{k=1}^n c_kt_k^j$ with $0\leq j\leq n+1$. By the binomial formula, we have 
    
\begin{equation*}
\label{4.3}\sum_{k=1}^n c_k(s+t_ku)^{n+1}=\sum_{j=0}^{n+1}\binom{n+1}{j}m_j s^{n+1-j}u^j
\end{equation*}

\noindent Comparing coefficients in \eqref{admissible-block}, we obtain
\[
m_0=\gamma,\qquad m_2=a,\qquad m_j=0\quad(1\leq j\leq n+1,\ j\neq 2)
\]
The coefficient matrix of the first $n$ moment equations $m_1,\ldots,m_n$ is
\[
\bigl(t_j^i\bigr)_{1\leq i,j\leq n}=\bigl(t_j^{i-1}\bigr)_{1\leq i,j\leq n}\operatorname{diag}(t_1,\ldots,t_n)
\]
Since the nodes are nonzero and pairwise distinct, both factors are invertible. Hence these equations
uniquely determine $c_1,\ldots,c_n$, so $\gamma=m_0$. It remains to impose $m_{n+1}=0$.
Multiplying $p_t(t_k)=0$ by $c_kt_k$ and summing over $k$ gives
\[
m_{n+1}=\sum_{j=1}^n(-1)^{j+1}e_j(t)m_{n+1-j}
\]
Since $m_2=a$ is the only nonzero moment among $m_1,\ldots,m_n$, we obtain
$m_{n+1}=(-1)^n a\,e_{n-1}(t)$. As $a\neq 0$, the assertion follows.
\end{proof}

\noindent Let
\[
\operatorname{Conf}_n(\mathbb C^\times)=\left\{(t_1,\ldots,t_n)\in(\mathbb C^\times)^n
\mid t_i\neq t_j \text{ for } i\neq j\right\}
\]
denote the space of ordered configurations of $n$ distinct nonzero nodes.

\begin{corollary} The space of ordered admissible configurations
\[
\mathcal A_n=\left\{t\in\operatorname{Conf}_n(\mathbb C^\times)\mid e_{n-1}(t)=0\right\}
\]
is a smooth hypersurface of dimension $n-1$. The quotient $\mathcal A_n/\mathfrak S_n$ is also smooth
of dimension $n-1$.
\end{corollary}

\begin{proof} Since $e_{n-1}(t)=e_n(t)\sum_{k=1}^n\frac1{t_k}$ and $e_n(t)\neq 0$, the admissibility condition is
equivalent to $\sum_{k=1}^n\frac1{t_k}=0$. So, coordinatewise inversion identifies $\mathcal A_n$
with an open subset of the hyperplane $\sum_{k=1}^n x_k=0$ in $\mathbb C^n$.
The first assertion follows. Since $\mathfrak S_n$ acts freely on $\mathcal A_n$,
the quotient is smooth of the same dimension.
\end{proof}

\begin{example} For $n=2$, the admissibility condition reduces to $t_1+t_2=0$. We get $\mathcal A_2=\{(\alpha,-\alpha)\mid\alpha\in\mathbb C^\times\}$. Since
\[
-\frac{1}{24\alpha^2}\bigl((s+\alpha u)^3+(s-\alpha u)^3\bigr)=-\frac14su^2-\frac{1}{12\alpha^2}s^3
\]
the corresponding coefficients and coupling parameter are $c_1=c_2=-\frac{1}{24\alpha^2}$ and $\gamma=-\frac{1}{12\alpha^2}$. Taking $\alpha=1$ recovers the first binary block of \eqref{An-Waring-decomposition}. Conversely, since $\alpha^2=-\frac{1}{12\gamma}$, the coupling parameter determines the admissible configuration uniquely
up to permutation.
\end{example}

\noindent\textbf{Compatibility between the Binary Blocks.} For $t\in\mathcal A_n$, let $c_1(t),\ldots,c_n(t)$
be the coefficients determined by \Cref{admissible-nodes} and set $\gamma(t)=\sum_{k=1}^n c_k(t)$. By \eqref{block-stratum}, two admissible configurations $t,t'\in\mathcal A_n$ yield an exact realization of $f_n$
if and only if $\gamma(t)=\gamma(t')$.

\begin{definition} The space of compatible ordered node configurations is the fiber product
\[
\mathcal C_n=\mathcal A_n\times_{\mathbb C}\mathcal A_n=\{(t,t')\in\mathcal A_n^2\mid\gamma(t)=\gamma(t')\}
\]
where both maps to $\mathbb C$ are given by $\gamma$.
\end{definition}

\noindent Up to neuron rescaling and permutation, the points of $\mathcal W_{f_n}$ are determined by compatible pairs
of admissible node configurations.

\section{Geometry of Realization Fibers for the \texorpdfstring{$A_n$}{An} Family} \label{section4}
\noindent We study the differential of the realization map
along the block-structured Waring stratum $\mathcal W_{f_n}$.
By \Cref{terracini-diff}, its image is the sum of three subspaces corresponding to the three blocks of the Waring
decomposition. We use apolarity to determine their dimensions and intersections.

\medskip
\noindent A related notion of excess dimension was studied
in \cite{graziani2026exceptionalsingularitiespolynomialneuralYENİ}
in terms of \emph{good parameters}. Here, we measure the dimension of the kernel modulo the infinitesimal directions
induced by neuron rescaling.

\begin{definition}\label{regular-parameter}
Let $\theta=((a_i,\ell_i))_{i=1}^w\in\Theta_{d,w}$ with $a_i\neq 0$ and $\ell_i\neq 0$ for all $i$.
The \emph{excess dimension} at $\theta$ is defined by
\[
\delta(\theta):=\dim\left(\frac{\ker(d\Phi_{d,w})_\theta}{T_\theta(T_w\cdot\theta)}\right)
=\dim\ker(d\Phi_{d,w})_\theta-w
\]
We say that $\theta$ is \emph{regular modulo rescaling} if $\ker(d\Phi_{d,w})_\theta=T_\theta(T_w\cdot\theta)$
or equivalently, if $\delta(\theta)=0$.
\end{definition}

\noindent We first present the computational evidence that led to the excess dimension formula and then prove
it for all $n\geq 2$. The corresponding Macaulay2 computations \cite{macaulay2} are given in
\Cref{sec:appendix}.

\subsection*{Computational Evidence} Consider first the cubic polynomial $f_2=z^3-sxy$,
whose minimal realization width is five by \Cref{An-minimal-width}. Since $\dim\Theta_{3,5}=25$ and $
\dim\operatorname{Sym}^3(\mathbb C^4)=20$ at any parameter point where the differential has rank $20$,
its kernel has dimension five. If all neuron coefficients and linear forms are nonzero, this kernel coincides with
the tangent space to the rescaling orbit. Such a parameter point is therefore regular modulo rescaling. Let $\theta_n$ denote the parameter point corresponding to the minimal Waring decomposition
\eqref{An-Waring-decomposition}. For $n=2$, a Macaulay2 computation gives $\operatorname{rank}(d\Phi_{3,5})_{\theta_2}=18$ and $\dim\ker(d\Phi_{3,5})_{\theta_2}=7$. Hence $\delta(\theta_2)=2$, corresponding to two additional infinitesimal kernel directions beyond neuron rescaling. The results for $n=2,3,4$ are summarized below.

\begin{table}[ht]
\centering
\small
\begin{tabular}{@{}cccc@{}}
\toprule
$n$ &
$\operatorname{rank}(d\Phi)_{\theta_n}$ &
$\dim\ker(d\Phi)_{\theta_n}$ &
$\delta(\theta_n)$\\
\midrule
$2$ & $18$ & $7$  & $2$\\
$3$ & $24$ & $11$ & $4$\\
$4$ & $30$ & $15$ & $6$\\
\bottomrule
\end{tabular}
\end{table}

\noindent These computations suggest the relation $\delta(\theta_n)=2n-2=2\mu(A_n)-2$ where $\mu(A_n)=n$ is the Milnor number of the $A_n$ singularity. We now establish this equality along the entire block-structured Waring stratum
$\mathcal W_{f_n}$ using Terracini's lemma \cite{landsbergteitler2010ranks}
and apolarity.

\subsection*{Terracini Reduction}  Let $V^\vee=\operatorname{Span}_{\mathbb C}
\{s,u,u',z\}$ and consider the realization map
\[
\Phi:=\Phi_{n+1,\,2n+1}\colon \Theta_{n+1,\,2n+1}\longrightarrow\operatorname{Sym}^{n+1}(V^\vee)
\]
Fix $\theta\in\mathcal W_{f_n}$. Up to neuron permutation and rescaling, the associated linear forms are
$z$, $\ell_k=s+t_ku$ and $\ell_k'=s+t_k'u'$ for $k=1,\ldots,n$. Since all output coefficients are nonzero, \Cref{terracini-diff} yields 
\begin{equation}\label{terracini-blocks}
\operatorname{im}(d\Phi)_\theta =\underbrace{\sum_{k=1}^n\ell_k^nV^\vee}_{\Sigma_A}
+\underbrace{\sum_{k=1}^n{\ell_k'}^nV^\vee}_{\Sigma_B}+\underbrace{z^nV^\vee}_{\Sigma_z}
\end{equation}

\noindent To compute the rank of $(d\Phi)_\theta$, we determine the dimensions of these three subspaces
and their intersections.

\subsection*{Apolarity of a Binary Block}  Since the two binary blocks have analogous structures,
it suffices to consider the first one with linear forms $\ell_k=s+t_ku$ for $k=1,\ldots,n$, where the nodes
$t_1,\ldots,t_n$ are pairwise distinct and nonzero. Denote by $\operatorname{Bin}_m(s,u):=\mathbb C[s,u]_m$
the space of binary forms of degree $m$ and set
\[
\begin{aligned}
U_A&=\operatorname{Span}_{\mathbb C}\{\ell_1^n,\ldots,\ell_n^n\}\subseteq\operatorname{Bin}_n(s,u),\\
W_A&=\operatorname{Span}_{\mathbb C}\{s\ell_k^n,u\ell_k^n:1\leq k\leq n\}
\subseteq\operatorname{Bin}_{n+1}(s,u)
\end{aligned}
\]

\begin{lemma}\label{annihilator-Ua}
The forms $\ell_1^n,\ldots,\ell_n^n$ are linearly independent.
In particular, $\dim U_A=n$. Moreover, the degree-$n$ component of the apolar annihilator of $U_A$ is generated by
\[
g_A=\prod_{k=1}^n(\partial_u-t_k\partial_s)
\]
So $s^n\notin U_A$ and 
\[
s^{n-1}u\in U_A\quad\Longleftrightarrow\quad e_{n-1}(t)=0.
\]
\end{lemma}

\begin{proof} Suppose that $\sum_{k=1}^n b_k\ell_k^n=0$.
Expanding the powers and comparing coefficients gives
\[
\sum_{k=1}^n b_kt_k^j=0,\qquad j=0,\ldots,n
\]
The first $n$ equations form an invertible Vandermonde system, since the nodes are pairwise distinct.
Hence $b_1=\cdots=b_n=0$ and $\dim U_A=n$. For every $k$, we have
$(\partial_u-t_k\partial_s)\ell_k^n=0$. Since the differential operators commute, $g_A$ annihilates
$U_A$. By the nondegeneracy of the apolar pairing
\[
\operatorname{Bin}_n(\partial_s,\partial_u)\times\operatorname{Bin}_n(s,u)\longrightarrow\mathbb C
\]
and the fact that $\dim\operatorname{Bin}_n(s,u)=n+1$, the degree-$n$ annihilator of $U_A$ is one-dimensional.
Hence we have
\[
U_A=\{F\in\operatorname{Bin}_n(s,u)\mid g_A(F)=0\}
\]
Expanding $g_A$ in terms of elementary symmetric polynomials gives
\[
g_A=\sum_{j=0}^n(-1)^{n-j}e_{n-j}(t)\partial_u^j\partial_s^{n-j}
\]
In particular, $g_A(s^n)=(-1)^ne_n(t)n!$ and $g_A(s^{n-1}u)=(-1)^{n-1}e_{n-1}(t)(n-1)!$. Since $e_n(t)=\prod_{k=1}^n t_k\neq 0$, both assertions
follow.
\end{proof}

\begin{lemma}\label{binary-block-tangent-span} Let $n\geq 2$ and assume that the nodes $t_1,\ldots,t_n$
are pairwise distinct. Then $W_A=\operatorname{Bin}_{n+1}(s,u)$.
In particular, $\dim W_A=n+2$.
\end{lemma}

\begin{proof}
Suppose that $D\in\operatorname{Bin}_{n+1}(\partial_s,\partial_u)$ annihilates $W_A$. Then
$D(s\ell_k^n)=D(u\ell_k^n)=0$ for $k=1,\ldots,n$. Under the apolar pairing, these conditions are equivalent
to the vanishing of both first partial derivatives of the binary form corresponding to $D$ at each point $[1:t_k]$.
Thus, this form vanishes to order at least two at each of the $n$ distinct points $[1:t_k]\in\mathbb P^1$.
Since $2n>n+1$ for every $n\geq 2$, a binary form of degree $n+1$ with this property must vanish identically.
Hence $D=0$, and the nondegeneracy of the apolar pairing yields $W_A=\operatorname{Bin}_{n+1}(s,u)$.
\end{proof}

\begin{corollary}\label{dim-block-span} We have the direct sum decompositions
\[
\Sigma_A=W_A\oplus u'U_A\oplus zU_A,\qquad \Sigma_B=W_B\oplus uU_B\oplus zU_B
\]
where $U_B$ and $W_B$ are defined analogously to $U_A$ and $W_A$. In particular,
we have $\dim\Sigma_A=\dim\Sigma_B=3n+2$. 
\end{corollary}

\begin{proof} By definition, we have $\Sigma_A=sU_A+uU_A+u'U_A+zU_A
=W_A+u'U_A+zU_A$. The sum is direct since the three summands have distinct
bidegrees in $(u',z)$. By \Cref{annihilator-Ua,binary-block-tangent-span},
$\dim\Sigma_A=\dim W_A+2\dim U_A=(n+2)+2n=3n+2$. The same argument applies to $\Sigma_B$.
\end{proof}

\subsection*{Intersection of the Binary Blocks} Having determined the dimensions of the individual
binary tangent contributions, we now examine their interaction.  The two blocks share the homogenizing variable
$s$, and their tangent contributions lie in the same homogeneous polynomial space.
The admissibility condition established in \Cref{admissible-nodes} plays a crucial
role in determining their intersection.

\begin{lemma}\label{intersect-blocks}
Assume that the node configurations of both binary blocks are admissible. Then we have $\Sigma_A\cap\Sigma_B
=\operatorname{Span}_{\mathbb C}\{s^{n+1},s^{n-1}uu'\}$. In particular, $\dim(\Sigma_A\cap\Sigma_B)=2$. 
\end{lemma}

\begin{proof}
Let $F\in\Sigma_A\cap\Sigma_B$. By \Cref{dim-block-span}, we have
\[\Sigma_A=W_A\oplus u'U_A\oplus zU_A,\qquad \Sigma_B=W_B\oplus uU_B\oplus zU_B\]

\noindent\textbf{Step 1. Terms involving $\boldsymbol{z}$. } Since
$U_A\subseteq\operatorname{Bin}_n(s,u)$ and $U_B\subseteq\operatorname{Bin}_n(s,u')$ we have
$U_A\cap U_B\subseteq \operatorname{Span}_{\mathbb C}\{s^n\}$. But, by \Cref{annihilator-Ua}, $s^n\notin U_A$ and $s^n\notin U_B$. So, we get $U_A\cap U_B=\{0\}$, hence we have $zU_A\cap zU_B=z(U_A\cap U_B)=\{0\}$. Thus $F$ contains no terms involving $z$ and $F\in(W_A\oplus u'U_A)\cap(W_B\oplus uU_B)$. 

\medskip
\noindent\textbf{Step 2. Possible common monomials.} The monomials occurring in $W_A+u'U_A$ are of the forms
$s^{n+1-j}u^j$ and $s^{n-j}u^ju'$ while those occurring in $W_B+uU_B$ are of the forms $s^{n+1-j}{u'}^j$ and $s^{n-j}u{u'}^j$.
Comparing these monomial supports, the only possible common monomials are $s^{n+1}$, $s^nu$, $s^nu'$ and $s^{n-1}uu'$. Therefore, there exist scalars
$\alpha,\beta,\eta,\lambda\in\mathbb C$ such that $F=\alpha s^{n+1}+\beta s^nu+\eta s^nu'+\lambda s^{n-1}uu'$.

\medskip
\noindent\textbf{Step 3. Application of admissibility.} Since $F\in\Sigma_B$, its component involving $u$ belongs to $uU_B$, so we have $\beta s^n+\lambda s^{n-1}u'\in U_B$. By admissibility and \Cref{annihilator-Ua}, we have $s^{n-1}u'\in U_B$ and $s^n\notin U_B$. This says that $\beta=0$. Similarly, since $F\in\Sigma_A$, we have $\eta s^n+\lambda s^{n-1}u\in U_A$. Using
$s^{n-1}u\in U_A$ and $s^n\notin U_A$, we conclude that $\eta=0$.  Hence, we have 
$ F=\alpha s^{n+1}+\lambda s^{n-1}uu'$
which proves the inclusion $\Sigma_A\cap\Sigma_B
\subseteq \operatorname{Span}_{\mathbb C} \{s^{n+1},s^{n-1}uu'\}$.

\medskip
\noindent\textbf{Step 4. Reverse inclusion.} By \Cref{binary-block-tangent-span}, $W_A=\operatorname{Bin}_{n+1}(s,u)$ and $W_B=\operatorname{Bin}_{n+1}(s,u')$. In particular, we have 
$s^{n+1}\in W_A\cap W_B \subseteq\Sigma_A\cap\Sigma_B$. Furthermore, admissibility gives $s^{n-1}u\in U_A$ and $s^{n-1}u'\in U_B$. Hence
$ s^{n-1}uu'=u'(s^{n-1}u)\in u'U_A\subseteq\Sigma_A $ and $s^{n-1}uu'=u(s^{n-1}u')\in uU_B\subseteq\Sigma_B$. Thus we have $s^{n-1}uu'\in\Sigma_A\cap\Sigma_B$. The reverse inclusion follows, proving $\Sigma_A\cap\Sigma_B=\operatorname{Span}_{\mathbb C}
\{s^{n+1},s^{n-1}uu'\}$. Since these two monomials are linearly independent, the intersection has dimension two.
\end{proof}

\begin{remark} The two generators of $\Sigma_A\cap\Sigma_B$ have distinct
algebraic origins. The pure power $s^{n+1}$ arises from the common homogenizing variable and the mixed monomial
$s^{n-1}uu'$ arises from the admissibility of the two node configurations. Hence, admissibility also governs the
intersection of the tangent contributions of the two binary blocks.
\end{remark}

\subsection*{Excess Dimension and the Milnor Number} 

\begin{theorem}\label{thm:waring-stratum-excess} For every $n\geq 2$ and every $\theta\in\mathcal W_{f_n}$, we have that $\operatorname{rank}(d\Phi)_\theta=6n+6$ and $\dim\ker(d\Phi)_\theta=4n-1$. In particular, the excess dimension is constant along $\mathcal W_{f_n}$ and given by
$\delta(\theta)=2n-2=2\mu(A_n)-2$. 
\end{theorem}

\begin{proof}
By \Cref{dim-block-span,intersect-blocks}, we know that 
$\dim(\Sigma_A+\Sigma_B)=2(3n+2)-2=6n+2$.
Every polynomial in $\Sigma_A+\Sigma_B$ has degree at most
one in $z$ while every monomial in $\Sigma_z=z^nV^\vee$
has degree at least $n\geq 2$ in $z$. Hence we get $(\Sigma_A+\Sigma_B)\cap\Sigma_z=\{0\}$.
Since $\dim\Sigma_z=4$, it follows from
\eqref{terracini-blocks} that
$\operatorname{rank}(d\Phi)_\theta=6n+2+4=6n+6$.
By the rank-nullity theorem, we obtain
$\dim\ker(d\Phi)_\theta=5(2n+1)-(6n+6)=4n-1$.
Finally, by \Cref{regular-parameter},
$$
\delta_W(A_n):=\delta(\theta)=(4n-1)-(2n+1)=2n-2=2\mu(A_n)-2$$
\end{proof}

\begin{remark}
The constancy of the differential rank along $\mathcal W_{f_n}$ does not imply its local constancy in the ambient parameter space.
The excess dimension is an infinitesimal invariant and need not coincide with the local dimension of the realization fiber
modulo rescaling.
\end{remark}

\subsection*{Stabilizer Directions in the Kernel} We study the infinitesimal kernel directions arising from the continuous symmetries of the target polynomial $f_n$.

\begin{proposition} Let $n\geq 2$ and $\theta\in\mathcal W_{f_n}$. Let $K_{\mathrm{res}}$ be the $(2n+1)$-dimensional space
of infinitesimal neuron-rescaling directions and
$K_{\mathrm{stab}}$ the two-dimensional space of infinitesimal
directions induced by the diagonal stabilizer of $f_n$ fixing $z$.
Then we have $K_{\mathrm{res}}\oplus K_{\mathrm{stab}}
\subseteq\ker(d\Phi)_\theta$ and
$$\dim\left(\frac{\ker(d\Phi)_\theta}
{K_{\mathrm{res}}\oplus K_{\mathrm{stab}}}\right)=2n-4$$
In particular, for $n=2$, we have
$\ker(d\Phi)_\theta=K_{\mathrm{res}}\oplus K_{\mathrm{stab}}$.
\end{proposition}

\begin{proof}
By \Cref{neuron-rescaling}, we have
\[
K_{\mathrm{res}}:=T_\theta(T_{2n+1}\cdot\theta)
\subseteq\ker(d\Phi)_\theta,
\qquad \dim K_{\mathrm{res}}=2n+1.
\]
Since $f_n=z^{n+1}-s^{n-1}xy$, its diagonal stabilizer
fixing $z$ is the two-dimensional algebraic torus
\[
G_n=\left\{(\lambda_s,\lambda_x,\lambda_y)
\in(\mathbb C^\times)^3
\mid\lambda_s^{n-1}\lambda_x\lambda_y=1\right\}.
\]
The action of $G_n$ on the input variables induces an action
on the realization parameters by composition with the linear
forms. Since $G_n$ preserves $f_n$, we obtain that 
$K_{\mathrm{stab}}:=T_\theta(G_n\cdot\theta)
\subseteq\ker(d\Phi)_\theta$. Up to neuron permutation and rescaling, the linear forms in the first binary block are $\ell_k=s+t_k(x+y)$.
The infinitesimal diagonal action is given by
\[
\dot\ell_k=\alpha s+t_k\beta x+t_k\eta y,
\qquad (n-1)\alpha+\beta+\eta=0.
\]
Since $t_k\neq 0$, the condition $\dot\ell_k=0$ implies
$\alpha=\beta=\eta=0$. Hence the infinitesimal action is
injective and $\dim K_{\mathrm{stab}}=2$. The diagonal action leaves the output coefficients unchanged,
whereas an infinitesimal neuron rescaling satisfies
$\dot a_i=-(n+1)\kappa_i a_i$. Since all $a_i$ are nonzero,
the condition $\dot a_i=0$ for all $i$ implies
$\kappa_i=0$ for all $i$. Thus,
$K_{\mathrm{res}}\cap K_{\mathrm{stab}}=\{0\}$.
Finally, by \Cref{thm:waring-stratum-excess}, we get 
$$
\dim\left(\frac{\ker(d\Phi)_\theta}{K_{\mathrm{res}}\oplus K_{\mathrm{stab}}}\right)=(4n-1)-(2n+3)=2n-4.
$$
\end{proof}

\begin{remark}
For $n\geq 3$, it remains to determine whether the remaining
$2n-4$ infinitesimal directions arise from deformations of
the two binary Waring decompositions satisfying the
compatibility condition $\gamma(t)=\gamma(t')$.
\end{remark}

\subsection*{Beyond the Block-Structured Waring Stratum} Although the diagonal stabilizer preserves $f_n$,
it need not preserve the two binary subspaces defining $\mathcal W_{f_n}$. We use this observation to show that
$\mathcal W_{f_n}$ does not exhaust the minimal realization fiber.

\begin{theorem}\label{exhaustion-minimal-fiber} For every $n\geq 2$, the block-structured Waring stratum
$\mathcal W_{f_n}$ is a proper subset of the minimal realization fiber $\mathcal F_{f_n}$, even modulo neuron
permutation and rescaling.
\end{theorem}

\begin{proof}
Let $\theta\in\mathcal W_{f_n}$ and consider the diagonal transformation
\[
g_b\colon(s,x,y,z)\longmapsto(s,bx,b^{-1}y,z), \qquad b\in\mathbb C^\times.
\]
Since $g_b$ preserves $f_n$, the parameter point $g_b\cdot\theta$ is again a minimal realization of $f_n$. Under this transformation, the linear forms of the two binary blocks become $s+t_k(bx+b^{-1}y)$ and $s+t_k'(bx-b^{-1}y)$ for 
$k=1,\ldots,n$. If $b^2\neq\pm1$, none of these forms belongs to $\operatorname{Span}_{\mathbb C}\{s,x+y\}\cup \operatorname{Span}_{\mathbb C}\{s,x-y\}$. Indeed, the ratio of the coefficients of $y$ and $x$
is $\pm b^{-2}$, whereas it is $\pm1$ for the prescribed binary blocks. Since this ratio is invariant under
rescaling, no neuron permutation or rescaling can bring $g_b\cdot\theta$ into $\mathcal W_{f_n}$.
\end{proof}

\noindent The family constructed in \Cref{exhaustion-minimal-fiber} has a direct interpretation in terms of the diagonal stabilizer introduced in the preceding subsection.

\begin{remark}
Since the realization map is equivariant under linear changes of variables, the rank of its differential is
constant along $G_n$-orbits. Hence we have $\delta(\theta)=2n-2$ for every $\theta\in G_n\cdot\mathcal W_{f_n}$. Whether this equality holds throughout the minimal realization fiber remains to be investigated. Moreover, the existence of minimal realizations outside $\mathcal W_{f_n}$ does not imply the existence of
distinct irreducible components of the realization fiber. The determination of these components is addressed
in \Cref{prob:P1}.
\end{remark}

\section{Homogeneous Realizations of the \texorpdfstring{$D_n$}{Dn} Family}
\label{Dn-regime}

\noindent Unlike the $A_n$ family, the $D_n$ family, defined by $D_n(x,y,z)=x^2+y^2z+z^{n-1}$ involves the mixed cubic term $y^2z$.

\subsection*{Explicit Four-Block Waring Decompositions} The homogenized polynomial of $D_n(x,y,z)$ is
\[
D_n^{\mathrm h}(s,x,y,z)=s^{n-3}x^2+s^{n-4}y^2z+z^{n-1}\in\mathbb C[s,x,y,z]_{n-1}
\]
Using the polarization identity $y^2z=\frac16(z+y)^3+\frac16(z-y)^3-\frac13z^3$ we obtain the decomposition
$D_n^{\mathrm h}=B_x+B_++B_-+B_0$ where
\[
\begin{aligned}
B_x&=s^{n-3}x^2, & B_+&=\frac16s^{n-4}(z+y)^3\\
B_0&=z^{n-1}-\frac13s^{n-4}z^3, & B_-&=\frac16s^{n-4}(z-y)^3
\end{aligned}
\]
The blocks $B_x,B_+$ and $B_-$ are binary monomials up to linear changes of variables and $B_0$ is a binary binomial. For $n\geq 8$, we first construct Waring decompositions of
these four blocks using roots of unity.
\medskip

\noindent\textit{The quadratic block.} Let $\eta$ be a primitive $(n-2)$-th root of unity. Since $k=2$ is the only exponent in $\{0,\ldots,n-1\}$ satisfying $k\equiv 2\pmod{n-2}$, the same argument as in
\Cref{An-explicit-decomposition} gives
$$B_x=\frac{1}{(n-2)\binom{n-1}{2}}\sum_{j=0}^{n-3}\eta^{-2j}(s+\eta^jx)^{n-1}$$
This decomposition has length $W_x=n-2$.

\medskip

\noindent\textit{The cubic blocks.} Let $\omega$ be a primitive $(n-3)$-rd root of unity. Since $k=3$ is the only exponent in $\{0,\ldots,n-1\}$ satisfying $k\equiv 3\pmod{n-3}$, the same argument gives
$$B_\pm=\frac{1}{6(n-3)\binom{n-1}{3}}\sum_{j=0}^{n-4}\omega^{-3j}
\bigl(s+\omega^j(z\pm y)\bigr)^{n-1}$$
Hence we have $W_+=W_-=n-3$.

\medskip

\noindent\textit{The central block.} Let $\xi$ be a primitive $(n-4)$-th root of unity. Choose $\rho\in\mathbb C^\times$
such that $\binom{n-1}{3}\rho^{n-4}=-\frac13$. Since $n\geq 8$, the only exponents in $\{0,\ldots,n-1\}$
satisfying $k\equiv 0\pmod{n-4}$ are $k=0$ and $k=n-4$. So, we get
$$\frac{1}{n-4}\sum_{j=0}^{n-5}(z+\rho\xi^js)^{n-1}=z^{n-1}+\binom{n-1}{3}\rho^{n-4}s^{n-4}z^3=B_0$$
Hence we have $W_0=n-4$.

\begin{theorem}\label{Dn-four-block-certificate}
For every $n\geq 8$, the homogenized polynomial $D_n^{\mathrm h}$
admits a four-block Waring decomposition of length $4n-12$. In particular, we have $\operatorname{rk}_W(D_n^{\mathrm h})\leq 4n-12$.
\end{theorem}

\begin{proof}
Summing the four block decompositions, we obtain a Waring decomposition of $D_n^{\mathrm h}$ of length
$$W_x+W_++W_-+W_0=(n-2)+2(n-3)+(n-4)=4n-12$$
\end{proof}

\noindent Let $\theta_{\mathrm{root}}\in\Theta_{n-1,\,4n-12}$ denote the parameter point corresponding to this decomposition. All its output coefficients are nonzero and the nodes in each block are pairwise distinct and nonzero.

\subsection*{The Admissible Four-Block Stratum} Since the four blocks share the homogenizing variable $s$,
each block may contain an additional multiple of $s^{n-1}$ provided that these terms cancel in their sum. Let $d,r\geq 1$ and $t_1,\ldots,t_r\in\mathbb C^\times$ be pairwise distinct. Set $M_j(c,t)=\sum_{i=1}^r c_it_i^j$ for $0\leq j\leq d$. By the binomial formula,
\[
\sum_{i=1}^r c_i(s+t_i u)^d=\sum_{j=0}^d\binom{d}{j}M_j(c,t)s^{d-j}u^j
\]
For $1\leq k\leq d$ and $A\in\mathbb C^\times$, the identity
\[
\sum_{i=1}^r c_i(s+t_i u)^d=As^{d-k}u^k+\gamma s^d
\]
is equivalent to the conditions $M_0(c,t)=\gamma$, $M_k(c,t)=\frac{A}{\binom{d}{k}}$
and $M_j(c,t)=0$ for $1\leq j\leq d$, $j\neq k$.

\begin{lemma}\label{Dn-admissible-binary-nodes}
Let $k\geq 2$, $d\geq 2k$, $r=d-k+1$ and $A\in\mathbb C^\times$. A configuration
$t=(t_1,\ldots,t_r)$ of pairwise distinct nonzero nodes admits coefficients $c_1,\ldots,c_r$ and a scalar $\gamma$ satisfying
\[
\sum_{i=1}^r c_i(s+t_i u)^d=As^{d-k}u^k+\gamma s^d
\]
if and only if $e_{r-k+1}(t)=\cdots=e_{r-1}(t)=0$. In this case, the coefficients $c_i$ and the scalar $\gamma$
are uniquely determined by the nodes.
\end{lemma}

\begin{proof} Set $a=A/\binom{d}{k}$. Since $d\geq 2k$, we have $k<r$.
Consider the equations $M_k=a$ and $M_j=0$ for $1\leq j\leq r$, $j\neq k$. Their coefficient matrix
\[
(t_j^i)_{1\leq i,j\leq r}=(t_j^{i-1})_{1\leq i,j\leq r}\operatorname{diag}(t_1,\ldots,t_r)
\]
is invertible since the nodes are distinct and nonzero. So these equations uniquely determine $c_1,\ldots,c_r$
and $\gamma=M_0$. Let
\[
p_t(T)=\prod_{i=1}^r(T-t_i)=\sum_{j=0}^r(-1)^je_j(t)T^{r-j}
\]
where $e_j(t)$ denotes the $j$-th elementary symmetric polynomial in the nodes. Since $p_t(t_i)=0$ for every $i$,
the quantities $M_m$ satisfy the recurrence
\[
M_m=\sum_{j=1}^r(-1)^{j+1}e_j(t)M_{m-j}, \qquad r\leq m\leq d
\]
For $1\leq j\leq k-1$, assuming that $M_{r+1},\ldots,M_{r+j-1}$ vanish, the only possibly
nonzero term on the right-hand side for $m=r+j$ is the one involving $M_k=a$. Hence
we get $M_{r+j}=(-1)^{r-k+j+1}e_{r-k+j}(t)a$. Since $a\neq 0$ and $d=r+k-1$, induction gives
\[
M_{r+1}=\cdots=M_d=0\quad\Longleftrightarrow\quad e_{r-k+1}(t)=\cdots=e_{r-1}(t)=0
\]
\end{proof}

\noindent\textit{The quadratic and cubic blocks.}
By \Cref{Dn-admissible-binary-nodes}, the node configurations
$t=(t_1,\ldots,t_{n-2})$ and $p^\pm=(p_1^\pm,\ldots,p_{n-3}^\pm)$ are admissible
if and only if $e_{n-3}(t)=0$ and $e_{n-5}(p^\pm)=e_{n-4}(p^\pm)=0$. The admissible nodes uniquely determine the coefficients $a_i$, $b_i^\pm$ and the scalars $\gamma_x$, $\gamma_\pm$ satisfying
\[
\begin{aligned}
\sum_{i=1}^{n-2}a_i(s+t_ix)^{n-1}&=B_x+\gamma_xs^{n-1}\\
\sum_{i=1}^{n-3}b_i^\pm \bigl(s+p_i^\pm(z\pm y)\bigr)^{n-1}&=B_\pm+\gamma_\pm s^{n-1}
\end{aligned}
\]
\noindent\textit{The central block.} Unlike the other three
blocks, $B_0$ is a binary binomial.

\begin{lemma} Let $n\geq 8$, $r=n-4$ and let $q=(q_1,\ldots,q_r)$ be a
configuration of pairwise distinct nonzero nodes. The equation
\[
\sum_{i=1}^r c_i(z+q_is)^{n-1}=B_0+\gamma_0s^{n-1}
\]
has a solution if and only if $e_1(q)=e_2(q)=0$ and $(-1)^{r+1}e_r(q)=-\frac{1}{3\binom{n-1}{3}}$. In this case, the coefficients $c_i$ and the scalar $\gamma_0$ are uniquely determined by the nodes.
\end{lemma}

\begin{proof}
Set $N_j=\sum_{i=1}^r c_iq_i^j$. Comparing coefficients gives
\[
N_0=1,\quad N_1=\cdots=N_{r-1}=0,\quad N_r=-\frac{1}{3\binom{n-1}{3}},\quad
N_{r+1}=N_{r+2}=0,\quad N_{r+3}=\gamma_0
\]
The equations for $N_0,\ldots,N_{r-1}$ form an invertible Vandermonde system and uniquely determine the coefficients
$c_i$. The recurrence in the proof of \Cref{Dn-admissible-binary-nodes} gives
\[
N_r=(-1)^{r+1}e_r(q),\quad N_{r+1}=e_1(q)N_r,\quad N_{r+2}=e_1(q)N_{r+1}-e_2(q)N_r
\]
Since $N_r\neq 0$, the vanishing of $N_{r+1}$ and $N_{r+2}$ is equivalent to $e_1(q)=e_2(q)=0$. Moreover, we have
\[
(-1)^{r+1}e_r(q)=-\frac{1}{3\binom{n-1}{3}}
\]
So we get $\gamma_0=N_{r+3}$ is uniquely determined by $q$.
\end{proof}

\medskip

\noindent\textit{Compatibility of the four blocks.} For $n\geq 8$, the \emph{admissible four-block stratum}
$\mathcal W_{D_n}^{(4)}\subseteq\Theta_{n-1,\,4n-12}$ consists of parameter points that, up to neuron permutation
and rescaling, admit a representative with linear forms
$$
\ell_i^x=s+t_ix,\qquad \ell_i^\pm=s+p_i^\pm(z\pm y),\qquad \ell_i^0=z+q_is$$
where the nodes are admissible, pairwise distinct and nonzero within each block. The coefficients satisfy the block identities above with $\gamma_x+\gamma_++\gamma_-+\gamma_0=0$. A point of $\mathcal W_{D_n}^{(4)}$ is called
\emph{nondegenerate} if all its output coefficients are nonzero. Summing the four block identities gives $D_n^{\mathrm h}$. The point $\theta_{\mathrm{root}}$ belongs to $\mathcal W_{D_n}^{(4)}$, is non-degenerate and satisfies
$\gamma_x=\gamma_+=\gamma_-=\gamma_0=0$. Hence we have
\[
\varnothing\neq\mathcal W_{D_n}^{(4)}\subseteq\Phi_{n-1,\,4n-12}^{-1}(D_n^{\mathrm h})
\]
\subsection*{Terracini Tangent Spaces and Block Intersections} Put $d=n-1$, $W=4n-12$ and $V^\vee=\operatorname{Span}_{\mathbb C}\{s,x,y,z\}$.
Let $\Phi=\Phi_{d,W}$ and $\theta\in\mathcal W_{D_n}^{(4)}$ be nondegenerate.
By \Cref{terracini-diff}, we have $\operatorname{im}(d\Phi)_\theta =\Sigma_x+\Sigma_++\Sigma_-+\Sigma_0$ where 
$$\Sigma_x=\sum_{i=1}^{d-1}(\ell_i^x)^{d-1}V^\vee ,\quad  \Sigma_\pm=\sum_{i=1}^{d-2}(\ell_i^\pm)^{d-1}V^\vee, \quad  \Sigma_0=\sum_{i=1}^{d-3}(\ell_i^0)^{d-1}V^\vee$$ 

\noindent\textbf{Dimensions of the Individual Blocks.}

\begin{proposition}\label{Dn-block-dimensions}
For every nondegenerate point of $\mathcal W_{D_n}^{(4)}$
with $n\geq 8$, we have $\dim\Sigma_x=3d-1$, $\dim\Sigma_\pm=3d-3$ and $\dim\Sigma_0=3d-5$. 
\end{proposition}

\begin{proof}
Let $U\subseteq V^\vee$ be a 2-dimensional subspace and $\ell_1,\ldots,\ell_r\in U$ be pairwise
non-proportional with $d-3\leq r\leq d$. Put $A_U=\operatorname{Span}_{\mathbb C}\{\ell_1^{d-1},\ldots,\ell_r^{d-1}\}$. 
Since $r\leq d$, the Vandermonde argument gives $\dim A_U=r$. For a complement $Q$ of $U$ in $V^\vee$,
we have
\[
\Sigma_U=\sum_{i=1}^r\ell_i^{d-1}V^\vee =UA_U\oplus QA_U\quad \text{with}\quad  \dim QA_U=2r
\]
As in the proof of \Cref{binary-block-tangent-span}, a degree-$d$ binary form in the apolar annihilator of
$UA_U$ must vanish to order at least two at each of the $r$ projective points corresponding to the $\ell_i$.
Since $d\geq 7$ and $r\geq d-3$, we have $2r>d$. So, the annihilator is zero and
$UA_U=\operatorname{Sym}^d(U)$. Hence we get $\dim\Sigma_U=d+1+2r$. Taking $r=d-1,d-2,d-3$ gives the expected dimensions.
\end{proof}

\noindent\textbf{Bases at $\theta_{\mathrm{root}}$.} Denote $p=z+y$, $m=z-y$, $v_+=p$, $v_-=m$ and
$A_b=\operatorname{Span}_{\mathbb C}\{(\ell_i^b)^{n-2}\}$ and $b\in\{x,+,-,0\}$. For the quadratic block, the sums
\[
\sum_{i=0}^{n-3}\eta^{-ki}(s+\eta^ix)^{n-2}, \qquad 0\leq k\leq n-3
\]
contain the monomials $s^{n-2-j}x^j$ with $j\equiv k\pmod{n-2}$. Since their monomial supports are nonempty and pairwise disjoint, these $n-2$ sums form a basis of $A_x$. Applying the same argument to the cubic blocks, we obtain

\begin{equation}\label{Dn-Fourier-outer}
\begin{aligned}
A_x&=\operatorname{Span}_{\mathbb C}
\bigl\{s^{n-2}+x^{n-2},
s^{n-2-j}x^j\mid 1\leq j\leq n-3\bigr\},\\
A_\pm&=\operatorname{Span}_{\mathbb C}
\bigl\{s^{n-2}+(n-2)sv_\pm^{n-3},
(n-2)s^{n-3}v_\pm+v_\pm^{n-2}, s^{n-2-j}v_\pm^j\mid\\
&\qquad \qquad \qquad  2\leq j\leq n-4\bigr\}
\end{aligned}
\end{equation}
For the central block, a basis of $A_0$ is given by
\[
\sum_{i=0}^{n-5}\xi^{-ki}(z+\rho\xi^is)^{n-2},
\qquad 0\leq k\leq n-5
\]
These sums have pairwise disjoint monomial supports
and each contains a monomial of $z$-degree at least three.

\medskip
\noindent\textbf{Block Intersections at $\theta_{\mathrm{root}}$.}

\begin{theorem}\label{Dn-root-intersections} Let $n\geq 8$ and set $\mathcal O=\Sigma_x+\Sigma_++\Sigma_-$.
At $\theta_{\mathrm{root}}$, we have
\[
\Sigma_x\cap\Sigma_+=\Sigma_-\cap(\Sigma_x+\Sigma_+)=\mathbb C s^{n-1}
\]
and
\[
\Sigma_0\cap\mathcal O=\operatorname{Span}_{\mathbb C}\{s^{n-1},s^{n-2}z,s^{n-4}z^3,s^{n-5}yz^3\}.
\]
In particular, we have $\dim\mathcal O=9n-18$ and $\dim(\Sigma_0\cap\mathcal O)=4$. 
\end{theorem}

\begin{proof} \textit{The intersection $\Sigma_x\cap\Sigma_+$.} Recall that
\[
\begin{aligned}
\Sigma_x&=\operatorname{Sym}^{n-1}\langle s,x\rangle \oplus pA_x\oplus mA_x\\
\Sigma_+&=\operatorname{Sym}^{n-1}\langle s,p\rangle \oplus xA_+\oplus mA_+
\end{aligned}
\]
Every element of $\Sigma_+$ has degree at most one in $x$. Let $F\in\Sigma_x\cap\Sigma_+$. By \Cref{Dn-Fourier-outer}, we have $F\in\operatorname{Span}_{\mathbb C}\{s^{n-1},s^{n-2}x,s^{n-3}xp,s^{n-3}xm\}$. Indeed, the generator $s^{n-2}+x^{n-2}$ of $A_x$ cannot contribute to $pA_x$ or $mA_x$ without introducing terms
of $x$-degree greater than one. In $xA_+$, the monomial $s^{n-2}x$ occurs together with
$sp^{n-3}x$, and $s^{n-3}xp$ occurs together with $xp^{n-2}$. Since neither $sp^{n-3}x$ nor $xp^{n-2}$ occurs in $F$,
the coefficients of $s^{n-2}x$ and $s^{n-3}xp$ must vanish. Moreover, $s^{n-3}xm$ cannot occur in $F$, since the
coefficient of $x$ in $\Sigma_+$ belongs to $A_+\subseteq\mathbb C[s,p]_{n-2}$.
Since $s^{n-1}$ belongs to both binary symmetric powers, we obtain $\Sigma_x\cap\Sigma_+=\mathbb C s^{n-1}$. 

\medskip
\noindent\textit{The intersection $\Sigma_-\cap(\Sigma_x+\Sigma_+)$.} Let $F\in\Sigma_-\cap(\Sigma_x+\Sigma_+)$ and write $F=F_x+F_+$ with $F_x\in\Sigma_x$ and $F_+\in\Sigma_+$. Since both $F$ and $F_+$ have degree at most one in $x$, the same holds for $F_x$. As above,
\[
F_x\in\operatorname{Span}_{\mathbb C}\{s^{n-1},s^{n-2}x,s^{n-3}xp,s^{n-3}xm\}
\]
Comparing the coefficients of $x$ gives a relation $P_--P_+=as^{n-2}+bs^{n-3}p+cs^{n-3}m, \qquad P_\pm\in A_\pm$. 
By \Cref{Dn-Fourier-outer}, the coefficients of $s^{n-2}$ and $s^{n-3}v_\pm$ in $P_\pm$ are determined by those of
$sv_\pm^{n-3}$ and $v_\pm^{n-2}$, respectively. Since $p$ and $m$ are independent variables, comparison
of the monomials of $p$-degree or $m$-degree at least two gives $P_+=P_-=0$. Hence $a=b=c=0$ and
$F_x\in\mathbb C s^{n-1}$. It remains to compare the spaces $\operatorname{Sym}^{n-1}\langle s,p\rangle+mA_+$ and $\operatorname{Sym}^{n-1}\langle s,m\rangle+pA_-$. Their only possible common mixed monomial is $s^{n-3}pm$. However, its occurrence in $mA_+$ or $pA_-$ also introduces $mp^{n-2}$ or $pm^{n-2}$, respectively. Neither of these monomials occurs in the other space. Similarly, the monomials $s^{n-2}p$ and $s^{n-2}m$ are excluded by comparing the coefficients of $spm^{n-3}$ and $smp^{n-3}$. So, we have $\Sigma_-\cap(\Sigma_x+\Sigma_+)=\mathbb C s^{n-1}$. By \Cref{Dn-block-dimensions},
\[
\dim\mathcal O=\dim\Sigma_x+\dim\Sigma_++\dim\Sigma_--2=(3n-4)+2(3n-6)-2=9n-18
\]

\noindent\textit{The central block: elimination of the $x$-linear part.}
Every element of $\Sigma_0$ can be written uniquely as $F=F_0(s,z)+xG(s,z)+yH(s,z)$ where $F_0\in\operatorname{Sym}^{n-1}\langle s,z\rangle$ and $G,H\in A_0$. Suppose that $F\in\mathcal O$.
Since $F$ has degree at most one in $x$, its coefficient of $x$ belongs to
\[
L=\operatorname{Span}_{\mathbb C}\{s^{n-2},s^{n-3}p,s^{n-3}m\}+A_++A_-
\]
Every element of $L$ is a sum of a polynomial in $(s,p)$ and a polynomial in $(s,m)$, so contains no
mixed monomial in $p$ and $m$. On the other hand, substituting $z=(p+m)/2$ into $s^az^j$ with $j\geq2$
introduces mixed monomials in $p$ and $m$. So, we have  $A_0\cap L\subseteq \operatorname{Span}_{\mathbb C}\{s^{n-2},s^{n-3}z\}$. The generators of $A_0$ have pairwise disjoint monomial
supports, and each contains a monomial of $z$-degree at least three. Thus $A_0\cap L=\{0\}$ and $G=0$. By the preceding coefficient comparison, the $x$-free part of $\mathcal O$ is
\[
\mathcal O^{(0)}=\operatorname{Sym}^{n-1}\langle s,p\rangle +\operatorname{Sym}^{n-1}\langle s,m\rangle
+mA_++pA_-
\]
Both $\operatorname{Sym}^{n-1}\langle s,z\rangle+yA_0$ and $\mathcal O^{(0)}$ are invariant under the involution
interchanging $p$ and $m$, which fixes $z$ and sends $y$ to $-y$.

\medskip
\noindent\textit{The even part of the central intersection.} For $j\geq4$, the expansion of
$s^{n-1-j}z^j=2^{-j}s^{n-1-j}(p+m)^j$ contains a monomial $p^am^b$ with $a,b\geq 2$. No such monomial occurs in $\mathcal O^{(0)}$. Thus all terms with $j\geq4$ are excluded. For $j=2$, we have $4s^{n-3}z^2=s^{n-3}p^2+2s^{n-3}pm+s^{n-3}m^2$. The monomial $s^{n-3}pm$ can only occur in $mA_++pA_-$
together with $mp^{n-2}$ or $pm^{n-2}$. Since these monomials cannot occur in the even element
under consideration, the coefficient of $s^{n-3}z^2$ must vanish. The monomials $s^{n-1}$ and $s^{n-2}z$ belong to
$\mathcal O^{(0)}$ by the binary symmetric-power summands and the identity $2z=p+m$. Moreover, we have
$8z^3=p^3+3p^2m+3pm^2+m^3$. Since $s^{n-4}p^2\in A_+$ and $s^{n-4}m^2\in A_-$,
we have $s^{n-4}z^3\in\mathcal O^{(0)}$. Hence the even part of the intersection is
$\operatorname{Span}_{\mathbb C}\{s^{n-1},s^{n-2}z,s^{n-4}z^3\}$. 

\medskip
\noindent\textit{The odd part of the central intersection.} Every odd element of $\Sigma_0$ has the form $yH$
with $H\in A_0$. For $j\geq4$, the expansion $yz^j=2^{-(j+1)}(p-m)(p+m)^j$ contains the monomial $p^{j-1}m^2$ with nonzero coefficient since $\binom{j}{2}-j\neq0$. Such a monomial cannot occur in $\mathcal O^{(0)}$.
The terms corresponding to distinct values of $j$ cannot cancel because they have distinct degrees in $(p,m)$.
From the generators of $A_0$ we get $H\in\mathbb C s^{n-5}z^3$. Using $16yz^3=p^4+2p^3m-2pm^3-m^4$, $s^{n-5}p^3\in A_+$ and $s^{n-5}m^3\in A_-$, we obtain $s^{n-5}yz^3\in\mathcal O^{(0)}$.
So, the odd part of the intersection is $\mathbb C s^{n-5}yz^3$. Combining the even and odd parts gives
\[
\Sigma_0\cap\mathcal O=\operatorname{Span}_{\mathbb C}\{s^{n-1},s^{n-2}z,s^{n-4}z^3,s^{n-5}yz^3\}
\]
These four monomials are linearly independent, so $\dim(\Sigma_0\cap\mathcal O)=4$.
\end{proof}

\subsection*{Differential Rank and Excess Dimension} By the Terracini decomposition, the rank of the realization differential at $\theta_{\mathrm{root}}$ is determined by the dimensions and intersections of the four tangent spaces.

\begin{proposition}\label{Dn-root-rank} For $n\geq 8$, at the four-block realization
$\theta_{\mathrm{root}}$, we have $\operatorname{rank}(d\Phi)_{\theta_{\mathrm{root}}}=12n-30$. 
\end{proposition}

\begin{proof}
Set $d=n-1$ and $\mathcal O=\Sigma_x+\Sigma_++\Sigma_-$. By \Cref{Dn-root-intersections}, we have
$\dim\mathcal O=9d-9$ and $\dim(\Sigma_0\cap\mathcal O)=4$. Moreover, by \Cref{Dn-block-dimensions}, $\dim\Sigma_0=3d-5$. So we have 
\[
\operatorname{rank}(d\Phi)_{\theta_{\mathrm{root}}}=\dim(\mathcal O+\Sigma_0)=(9d-9)+(3d-5)-4=12d-18=12n-30
\]
\end{proof}

\begin{proposition}\label{D-rank-upper}
For $n\geq 8$, at every nondegenerate point $\theta\in\mathcal W_{D_n}^{(4)}$, we have
$\operatorname{rank}(d\Phi)_\theta\leq 12n-30$. 
\end{proposition}

\begin{proof} Set $d=n-1$ and $\mathcal O=\Sigma_x+\Sigma_++\Sigma_-$.
Since each of the three outer tangent spaces contains $s^d$, by \Cref{Dn-block-dimensions},
\[
\dim\mathcal O\leq\dim\Sigma_x+\dim\Sigma_++\dim\Sigma_--2=(3d-1)+2(3d-3)-2=9d-9
\]
Recall that $p=z+y$ and $m=z-y$. Since each block contains the corresponding binary symmetric
power, we have
\[
s^d\in\Sigma_0\cap\mathcal O,\qquad s^{d-1}z=\frac12(s^{d-1}p+s^{d-1}m)\in\Sigma_0\cap\mathcal O
\]
Let $P_+=\frac16s^{d-3}p^3+\gamma_+s^d$ and $P_-=\frac16s^{d-3}m^3+\gamma_-s^d$ be the polynomials realized by the two cubic blocks. Since each $P_\pm$ is a linear combination of $d$-th powers
of linear forms in its block, the product of any first derivative of $P_\pm$ with a linear form belongs to
$\Sigma_\pm$. In particular, we have 
\[
m\partial_pP_+=\frac12s^{d-3}mp^2\in\Sigma_+,\qquad p\partial_mP_-=\frac12s^{d-3}pm^2\in\Sigma_-
\]
Since $s^{d-3}p^3,s^{d-3}m^3\in\mathcal O$, the equality $8z^3=p^3+3p^2m+3pm^2+m^3$ gives $s^{d-3}z^3\in\mathcal O$. Hence we get $s^{d-3}z^3\in\Sigma_0\cap\mathcal O$. Moreover, we have 
\[
\partial_sP_+=\frac{d-3}{6}s^{d-4}p^3+d\gamma_+s^{d-1}
\]
Since $p\partial_sP_+,m\partial_sP_+\in\Sigma_+$ and $s^{d-1}p,s^{d-1}m\in\mathcal O$, we have
$s^{d-4}p^4,\ s^{d-4}mp^3\in\mathcal O$. Similarly, using $\partial_sP_-$, we obtain
$s^{d-4}m^4$ and $s^{d-4}pm^3\in\mathcal O$. The equality $16yz^3=p^4+2p^3m-2pm^3-m^4$ 
gives $s^{d-4}yz^3\in\mathcal O$. We also have $s^{d-1}y=\frac12(s^{d-1}p-s^{d-1}m)\in\mathcal O$. For the central block, put $P_0=z^d-\frac13s^{d-3}z^3+\gamma_0s^d$. Then
\[
H:=y\partial_sP_0=-\frac{d-3}{3}s^{d-4}yz^3+d\gamma_0s^{d-1}y\in\Sigma_0
\]
Since both terms on the right-hand side belong to $\mathcal O$, we have $H\in\Sigma_0\cap\mathcal O$.
The four elements $s^d$, $s^{d-1}z$, $s^{d-3}z^3$ and $H$ are linearly independent since the first three are distinct
monomials in $s,z$ and $H$ is a nonzero polynomial divisible by $y$. Hence $\dim(\Sigma_0\cap\mathcal O)\geq4$.
By \Cref{Dn-block-dimensions}, we have
\[
\begin{aligned}
\operatorname{rank}(d\Phi)_\theta&=\dim(\mathcal O+\Sigma_0)=\dim\mathcal O+\dim\Sigma_0-\dim(\Sigma_0\cap\mathcal O)\\
&\leq(9d-9)+(3d-5)-4=12d-18=12n-30
\end{aligned}
\]
\end{proof}

\noindent By \Cref{Dn-root-rank,D-rank-upper}, the differential rank attains its maximum on the nondegenerate admissible stratum at $\theta_{\mathrm{root}}$.

\begin{theorem}\label{Dn-generic-excess} Let $n\geq8$. There exists a nonempty Zariski-open subset
$\mathcal W_{D_n}^{\circ}\subseteq\mathcal W_{D_n}^{(4)}$ consisting of non-degenerate realization parameters such that  $\operatorname{rank}(d\Phi)_\theta=12n-30$ and $\dim\ker(d\Phi)_\theta=8n-30$ for every $\theta\in\mathcal W_{D_n}^{\circ}$. The excess dimension modulo neuron rescaling is constant on
$\mathcal W_{D_n}^{\circ}$ and is given by $\delta_W(D_n)=4n-18=4\mu(D_n)-18$. 
\end{theorem}

\begin{proof} The entries of the differential matrix are regular functions
of the realization parameters. By \Cref{Dn-root-rank}, there exists a $(12n-30)\times(12n-30)$ minor of this matrix
that is nonzero at $\theta_{\mathrm{root}}$. Its nonvanishing defines a Zariski-open subset of
$\mathcal W_{D_n}^{(4)}$. The intersection of this subset with the non-degenerate locus gives a nonempty Zariski-open subset $\mathcal W_{D_n}^{\circ}$ on which we have $\operatorname{rank}(d\Phi)_\theta\geq12n-30$.
By \Cref{D-rank-upper}, the reverse inequality holds. So we have $\operatorname{rank}(d\Phi)_\theta=12n-30$ 
for every $\theta\in\mathcal W_{D_n}^{\circ}$. Since $W=4n-12$ and $\dim V^\vee=4$, we have
$\dim\Theta_{n-1,\,4n-12}=5W=20n-60$. By the rank-nullity theorem, we get $\dim\ker(d\Phi)_\theta
=(20n-60)-(12n-30)=8n-30$. Since the infinitesimal neuron-rescaling space has dimension
$W=4n-12$, we have $\delta_W(D_n)=\dim\ker(d\Phi)_\theta-W
=4n-18$. The fact that $\mu(D_n)=n$ gives $\delta_W(D_n)=4\mu(D_n)-18$.
\end{proof}

\noindent The rank at $\theta_{\mathrm{root}}$ was verified in Macaulay2 for $8\leq n\leq15$ (see \Cref{sec:appendix}).

\noindent\textit{Infinitesimal stabilizer directions.} As in the $A_n$ case, the differential kernel also contains
directions induced by continuous symmetries of the target polynomial. The diagonal transformations
\[
(s,x,y,z)\longmapsto (e^{\alpha t}s,e^{\beta t}x,e^{\gamma t}y,e^{\delta t}z)
\]
preserve $D_n^{\mathrm h}$ if and only if $(n-3)\alpha+2\beta=0$, $(n-4)\alpha+2\gamma+\delta=0$ and $(n-1)\delta=0$. Equivalently, we have $\delta=0$, $\beta=-\frac{n-3}{2}\alpha $ and $\gamma=-\frac{n-4}{2}\alpha$.
Hence the infinitesimal diagonal stabilizer of $D_n^{\mathrm h}$ is one-dimensional. Its induced direction in the differential kernel is independent of the neuron-rescaling directions. Indeed,
for a linear form $\ell_i^x=s+t_ix$ in the quadratic block, the infinitesimal variation
\[
\dot\ell_i^x=\alpha s-\frac{n-3}{2}\alpha t_ix
\]
is proportional to $\ell_i^x$ if $\alpha=0$ (since $t_i\neq0$). On $\mathcal W_{D_n}^{\circ}$, the quotient
of the differential kernel by the infinitesimal neuron-rescaling and diagonal stabilizer directions
has dimension $\dim\ker(d\Phi)_\theta-W-1=\delta_W(D_n)-1=4n-19$. 

\subsection*{Low-Index Cases} The condition $n\geq 8$ ensures that the only multiples of
$n-4$ between $0$ and $n-1$ are $0$ and $n-4$, given in the root of unity construction of the central block. The cases $4\leq n\leq7$ are treated separately. Exact computations give Waring decompositions of lengths $5$, $10$, $14$ and $17$ for $D_4^{\mathrm h}$, $D_5^{\mathrm h}$, $D_6^{\mathrm h}$ and $D_7^{\mathrm h}$,
respectively. Since $D_4^{\mathrm h}$ depends essentially on four variables and is singular, it cannot have Waring rank four: every cubic of rank four in four essential variables is linearly equivalent to a smooth Fermat cubic. Thus $\operatorname{rk}_W(D_4^{\mathrm h})=5$. The minimality of the remaining decompositions is not
established here.
\begin{table}[ht]
\centering
\tiny 
\begin{tabular}{@{}ccc@{}}
\toprule
Singularity & Activation degree & Waring rank upper bound\\
\midrule
$D_4$ & $3$ & $5$\\
$D_5$ & $4$ & $10$\\
$D_6$ & $5$ & $14$\\
$D_7$ & $6$ & $17$\\
$D_n,\ n\geq8$ & $n-1$ & $4n-12$\\
\bottomrule
\end{tabular}
\caption{Realization widths for the homogenized $D_n$}
\end{table}

\section{Realization Fibers and Singular Learning Theory}\label{sec:SLT}

\noindent\textbf{Zero Loss and Realization Fibers.} Let $\Theta_{\mathbb R}$ be the real parameter space,
$\rho$ a probability distribution on $\mathbb R^4$ and $f$ a real target polynomial. We consider the population
squared loss
\[
K(\theta)=\frac12\mathbb E_{X\sim\rho}\bigl[(N_\theta(X)-f(X))^2\bigr]
\]
and its zero-loss set $W_0=\{\theta\in\Theta_{\mathbb R}\mid K(\theta)=0\}$. Given a basis $m_1,\ldots,m_M$ of the coefficient space, we write $N_\theta-f=\sum_{\alpha=1}^M r_\alpha(\theta)m_\alpha$ and denote by $r(\theta)$ the corresponding coefficient vector. The Gram matrix associated with $\rho$ is defined by
\[
G_{\alpha\beta}=\mathbb E_{X\sim\rho}[m_\alpha(X)m_\beta(X)]
\]

\begin{proposition} Assume that $G$ is well-defined and positive definite. Then the zero-loss set
coincides with the real realization fiber:
$W_0=\mathcal F_f(\mathbb R)$.
\end{proposition}

\begin{proof}
In terms of the coefficient vector $r(\theta)$, the loss is
given by $K(\theta)=\frac12r(\theta)^{\mathsf T}G\,r(\theta)$.
Since $G$ is positive definite, $K(\theta)=0$ if and only if
$r(\theta)=0$, or equivalently, $N_\theta=f$.
Hence we get $W_0=\mathcal F_f(\mathbb R)$.
\end{proof}

\noindent {\bf The Hessian and the Realization Jacobian.} Let $J_\theta=Dr(\theta)$ denote the Jacobian of the coefficient residual map.

\begin{proposition}\label{Gauss-Newton} We have $\nabla K(\theta^\ast)=0$ and $\nabla^2K(\theta^\ast)=J_{\theta^\ast}^{\mathsf T}GJ_{\theta^\ast}$ at every exact realization $\theta^\ast\in\mathcal F_f(\mathbb R)$. If $G$ is positive definite, then we have $\ker\nabla^2K(\theta^\ast)=\ker J_{\theta^\ast}$ and $\operatorname{rank}\nabla^2K(\theta^\ast)=\operatorname{rank}J_{\theta^\ast}$. 
\end{proposition}

\begin{proof}
Differentiating $K=\frac12r^{\mathsf T}Gr$ gives $\nabla K=J^{\mathsf T}Gr$ and
\[
\nabla^2K=J^{\mathsf T}GJ+\sum_{\alpha=1}^M(Gr)_\alpha\nabla^2r_\alpha
\]
Since $r(\theta^\ast)=0$, the gradient vanishes and the Hessian reduces to $J_{\theta^\ast}^{\mathsf T}GJ_{\theta^\ast}$. By positive definiteness of $G$, we have $v^{\mathsf T}J_{\theta^\ast}^{\mathsf T}GJ_{\theta^\ast}v=0$ if and only if $J_{\theta^\ast}v=0$. So the Hessian and the Jacobian have the same kernel and the same rank.
\end{proof}

\noindent\textbf{From Complex to Real Realizations.} To relate the preceding rank computations over $\mathbb C$ to singular learning theory, we consider the real locus $\mathcal W_{f_n}(\mathbb R)$ of the block-structured
Waring stratum.

\begin{proposition}\label{prop:real-stratum-points}
For every $n\geq2$, the stratum $\mathcal W_{f_n}$ contains real points.
\end{proposition}

\begin{proof}
Choose distinct positive real numbers $t_1,\ldots,t_{n-1}$ and set
\[
t_n=-\left(\sum_{k=1}^{n-1}t_k^{-1}\right)^{-1}
\]
The nodes $t_1,\ldots,t_n$ are distinct and nonzero and
satisfy $\sum_{k=1}^n t_k^{-1}=0$ or equivalently,
$e_{n-1}(t)=0$. By \Cref{admissible-nodes}, these nodes
are admissible. Since the corresponding linear system
has real coefficients and a unique solution,
$c_k$ and $\gamma$ are real. For the second block, take $t'_k=t_k$ and $c'_k=-c_k$. The compatibility condition is satisfied and adding
the summand $z^{n+1}$ gives a real point of
$\mathcal W_{f_n}$ by \eqref{block-stratum}.
\end{proof}

\noindent Since the rank of a real matrix is unchanged under complexification, \Cref{thm:waring-stratum-excess} implies that $\operatorname{rank}J_{\theta^\ast}=6n+6$ for every $\theta^\ast\in\mathcal W_{f_n}(\mathbb R)$.

\begin{corollary}
For every $n\geq2$, we have $\operatorname{rk}_{\mathbb R}(f_n)
=\operatorname{rk}_{\mathbb C}(f_n)=2n+1$.
\end{corollary}

\begin{proof}
By \Cref{prop:real-stratum-points}, $f_n$ admits a real
Waring decomposition with $2n+1$ summands. Together with
\Cref{An-minimal-width}, this gives
\[
2n+1=\operatorname{rk}_{\mathbb C}(f_n)
\leq\operatorname{rk}_{\mathbb R}(f_n)\leq2n+1.
\]
\end{proof}

\noindent\textbf{Local RLCT under a Constant-Rank Hypothesis.}
Let $\theta^\ast\in W_0$ and let $U$ be a sufficiently small
neighborhood of $\theta^\ast$. For a positive real-analytic
prior density $\varphi$, consider the local sublevel volume
\[
V_{\theta^\ast}(\varepsilon)
=\int_{U\cap\{K\leq\varepsilon\}}\varphi(\theta)\,d\theta
\]
The local real log canonical threshold (RLCT)
$\lambda_{\mathrm{loc}}$ and its multiplicity
$m_{\mathrm{loc}}$ are determined by the asymptotic relation
\[
V_{\theta^\ast}(\varepsilon)
\sim C\varepsilon^{\lambda_{\mathrm{loc}}}
\left(\log\frac{1}{\varepsilon}\right)^{m_{\mathrm{loc}}-1},
\qquad \varepsilon\to0^+
\]
where $C>0$ \cite{watanabe2009algebraic,lau2023local}.

\begin{proposition} Let $\theta^\ast\in W_0$ and set $P=\dim\Theta_{\mathbb R}$.
Assume that $G$ is positive definite and that $J_\theta$
has constant rank $q>0$ in an open neighborhood of
$\theta^\ast$. Then $W_0$ is locally a real analytic submanifold of
codimension $q$. Moreover, there exist real-analytic
coordinates $(u,v)\in\mathbb R^q\times\mathbb R^{P-q}$
centered at $\theta^\ast$ in which
$W_0=\{u=0\}$ and $K(u,v)=u_1^2+\cdots+u_q^2$.
For any real-analytic prior density strictly positive
near $\theta^\ast$, we have
\[
\lambda_{\mathrm{loc}}(\theta^\ast)=\frac q2 \ \text{and} \ m_{\mathrm{loc}}(\theta^\ast)=1.
\]
\end{proposition}

\begin{proof}
By the real analytic constant rank theorem, $W_0=r^{-1}(0)$
is locally a real analytic submanifold of codimension $q$
with $T_\theta W_0=\ker J_\theta$.
By \Cref{Gauss-Newton}, along $W_0$ we have $\nabla K=0$
and $\nabla^2K=J^{\mathsf T}GJ$. Since $G$ is positive definite,
we have $\ker\nabla^2K=\ker J=T_\theta W_0$. Hence $K$ satisfies the Morse-Bott condition and the
real analytic Morse-Bott lemma gives the given normal form. In these coordinates, the sublevel set is given by
$\|u\|^2\leq\varepsilon$. Since the transformed density
is analytic and strictly positive, integration over a
sufficiently small product neighborhood gives
$V_{\theta^\ast}(\varepsilon)\sim C\varepsilon^{q/2}$
with $C>0$. Hence the values of $\lambda_{\mathrm{loc}}$
and $m_{\mathrm{loc}}$ follow. 
\end{proof}

\begin{corollary}
Assume that $G$ is positive definite. For every $n\geq2$
and every $\theta^\ast\in\mathcal W_{f_n}(\mathbb R)$,
the Hessian $\nabla^2K(\theta^\ast)$ has rank $6n+6$
and its kernel has dimension $4n-1$. Modulo the
infinitesimal neuron-rescaling directions, the Hessian
kernel has dimension $2n-2=2\mu(A_n)-2$.
\end{corollary}

\begin{proof}
By \Cref{Gauss-Newton,thm:waring-stratum-excess},
the Hessian and the realization differential have the
same kernel and rank. The result follows from the
dimension formulas in \Cref{thm:waring-stratum-excess}
and $\mu(A_n)=n$.
\end{proof}

\section{Discussion and Further Directions} \label{sec:discussion}

\noindent The results for the $A_n$ and $D_n$ families arise natural questions about the interplay between the geometry of realization fibers.

\begin{problem}\label{prob:P1}
Study the global and local geometry of realization fibers at minimal width with emphasis on the relation
between their irreducible components and the excess dimension of the Jacobian kernel. Investigate how this
geometry changes when the width increases.
\end{problem}

\begin{problem} Extend the study of realization fibers to other singularities, in particular to the exceptional singularities $E_6$, $E_7$
and $E_8$, as well as to unimodal and non-isolated singularities.
\end{problem}

\begin{problem} Determine the local RLCT and its multiplicity at real block structured realizations of $A_n$. In particular,
investigate whether the loss satisfies the Morse-Bott condition at these points.
\end{problem}

\section{Appendix: Computational Verification with Macaulay2}
\label{sec:appendix}

\noindent The results of \Cref{thm:waring-stratum-excess,Dn-generic-excess}
are supplemented by exact computations in Macaulay2 \cite{macaulay2}, version \texttt{1.26.06}, over number
fields or finite fields. The Macaulay2 scripts used for these computations are
provided as ancillary files. For each computation, we:

\noindent $(i)$ construct the block-structured Waring decomposition over the chosen coefficient field,

\noindent $(ii)$ verify the identity $N_\theta=f$ coefficient by coefficient,

\noindent $(iii)$ construct the Jacobian matrix of the realization map $\Phi$,

\noindent $(iv)$ compute its rank, kernel dimension and excess dimension.

\noindent\textbf{Verification for the $A_n$ family.}
For $2\leq n\leq12$, the computations give $\operatorname{rank}d\Phi=6n+6$,
$\dim\ker d\Phi=4n-1$ and $\delta_W(A_n)=2n-2$, confirming the formulas of \Cref{thm:waring-stratum-excess}.

\noindent\textbf{Verification for the $D_n$ family.}
For $8\leq n\leq15$, we verify the root of unity decompositions of \Cref{Dn-four-block-certificate}
and compute the corresponding differential ranks. The results are given in \Cref{tab:Dn-cert}.

\begin{table}[ht]
\centering
\tiny
\begin{tabular}{rrrrrl}
\toprule
$n$ & $W$ & $\operatorname{rank}d\Phi$
& $\dim\ker d\Phi$ & $\delta_W$ & Field\\
\midrule
8  & 20 & 66  & 34 & 14 & $\mathbb F_{541}$\\
9  & 24 & 78  & 42 & 18 & $\mathbb F_{211}$\\
10 & 28 & 90  & 50 & 22 & $\mathbb F_{337}$\\
11 & 32 & 102 & 58 & 26 & $\mathbb F_{1009}$\\
12 & 36 & 114 & 66 & 30 & $\mathbb F_{12241}$\\
13 & 40 & 126 & 74 & 34 & $\mathbb F_{34651}$\\
14 & 44 & 138 & 82 & 38 & $\mathbb F_{21121}$\\
15 & 48 & 150 & 90 & 42 & $\mathbb F_{42901}$\\
\bottomrule
\end{tabular}
\caption{Finite-field computations for the $D_n$ family.}
\label{tab:Dn-cert}
\end{table}

\noindent For all tested values of $n$, the computed ranks,
kernel dimensions and excess dimensions agree with the
formulas of \Cref{Dn-root-rank,Dn-generic-excess}.

\bibliographystyle{amsalpha}
\bibliography{ref}

@article{Arnold1972,
  author  = {Arnold, V.I.},
  title   = {Normal Forms for Functions Near Degenerate Critical
             Points, the Weyl Groups {$A_k$, $D_k$, $E_k$}
             and Lagrangian Singularities},
  journal = {Functional Analysis and Its Appl.},
  volume  = {6},
  pages   = {254-272},
  year    = {1972}
}

@article{CarliniCatalisanoGeramita,
  author  = {Carlini, E. and Catalisano, M.V.
             and Geramita, A.V.},
  title   = {The Solution to the Waring Problem for Monomials
             and the Sum of Coprime Monomials},
  journal = {J. of Algebra},
  volume  = {370},
  pages   = {5-14},
  year    = {2012},
  doi     = {10.1016/j.jalgebra.2012.07.028}
}

@article{DuVal1934,
  author  = {Du Val, P.},
  title   = {On Isolated Singularities of Surfaces Which Do Not Affect the Conditions of Adjunction I},
  journal = {Proc. of the Cambridge Phil.Soc.},
  volume  = {30},
  pages   = {453-459},
  year    = {1934}
}

@misc{finkel2024activation,
  author        = {Finkel, B. and Rodriguez, J.I.
                   and Wu, C. and Yahl, T.},
  title         = {Activation Degree Thresholds and Expressiveness of Polynomial Neural Networks},
  year          = {arxiv 2025},
  eprint        = {2408.04569},
  archivePrefix = {arXiv},
  primaryClass  = {cs.LG},
  doi           = {10.2140/astat.2025.16.113}
}

@misc{macaulay2,
  author       = {Grayson, D.R. and Stillman, M.E.},
  title        = {{Macaulay2}, a Software System for Research in Algebraic Geometry},
  year         = {1992},
  howpublished = {Available at \url{https://www.macaulay2.com}}
}

@misc{graziani2026exceptionalsingularitiespolynomialneuralYENİ,
  author        = {Graziani,G.},
  title         = {Exceptional Singularities in Polynomial Neural Networks},
  year          = {arxiv 2026},
  eprint        = {2606.18440},
  archivePrefix = {},
  primaryClass  = {math.AG}
}

@book{iarrobino1999powers,
  author    = {Iarrobino, A. and Kanev, V.},
  title     = {Power Sums, Gorenstein Algebras,
               and Determinantal Loci},
  series    = {Lec. Notes in Math.},
  volume    = {1721},
  publisher = {Springer},
  address   = {Berlin, Heidelberg},
  year      = {1999},
  doi       = {10.1007/BFb0093426}
}

@inproceedings{kileel2019expressive,
  author    = {Kileel, J. and Trager, M. and Bruna, J.},
  title     = {On the Expressive Power of Deep Polynomial Neural Networks},
  booktitle = {Advances in Neural Information Processing Syst.},
  volume    = {32},
  pages     = {10310-10319},
  year      = {2019}
}

@misc{kohn2026monomial,
  author        = {Kohn, K. and Marchetti, G.L.
                   and Shabir, F. and Shahverdi, V.
                   and Wang, W.},
  title         = {Singular Learning and Occam's Razor in Deep Monomial Networks},
  year          = {2026},
  eprint        = {2606.28464},
  archivePrefix = {arXiv},
  primaryClass  = {cs.LG}
}

@article{kubjas2024geometry,
  author  = {Kubjas, K. and Li, J. and Wiesmann, M.},
  title   = {Geometry of Polynomial Neural Networks},
  journal = {Algebraic Statistics},
  volume  = {15},
  number  = {2},
  pages   = {295-328},
  year    = {2024},
  doi     = {10.2140/astat.2024.15.295}
}

@article{landsbergteitler2010ranks,
  author  = {Landsberg, J.M. and Teitler, Z.},
  title   = {On the Ranks and Border Ranks of Symmetric Tensors},
  journal = {Foundations of Computational Math.},
  volume  = {10},
  number  = {3},
  pages   = {339-366},
  year    = {2010},
  doi     = {10.1007/s10208-009-9055-3}
}

@inproceedings{lau2023local,
  author    = {Lau, E. and Furman, Z. and Wang, G.
               and Murfet, D. and Wei, S.},
  title     = {The Local Learning Coefficient:
               A Singularity-Aware Complexity Measure},
  booktitle = {Proc. of the 28th Int. Conf.
               on Artificial Intelligence and Statistics},
  series    = {Proc. of Machine Learning Research},
  volume    = {258},
  pages     = {244-252},
  publisher = {PMLR},
  year      = {2025},
  url       = {https://proceedings.mlr.press/v258/lau25a.html}
}

@article{leTosun2004,
  author  = {L{\^e}, D.T. and Tosun, M.},
  title   = {Combinatorics of Rational Singularities},
  journal = {Commentarii Math. Helvetici},
  volume  = {79},
  number  = {3},
  pages   = {582-604},
  year    = {2004}
}

@inproceedings{marchetti2025invitation,
  author    = {Marchetti, G.L. and Shahverdi, V.
               and Mereta, S. and Trager, M.
               and Kohn, K.},
  title     = {Position: Algebra Unveils Deep Learning-An Invitation to Neuroalgebraic Geometry},
  booktitle = {Proceedings of the 42nd Int. Conf.
               on Machine Learning},
  series    = {Proc. of Machine Learning Research},
  volume    = {267},
  pages     = {81759-81773},
  publisher = {PMLR},
  year      = {2025},
  url       = {https://proceedings.mlr.press/v267/marchetti25a.html}
}

@book{Milnor,
  author    = {Milnor, J.},
  title     = {Singular Points of Complex Hypersurfaces},
  series    = {Ann.of Math. Studies},
  volume    = {61},
  publisher = {Princeton Univ. Press},
  year      = {1968}
}

@inproceedings{shahverdi2026razor,
  author    = {Shahverdi, V. and Marchetti, G.L.
               and Kohn, K.},
  title     = {Learning on a Razor's Edge: Identifiability and Singularity of Polynomial Neural Networks},
  booktitle = {Int. Conf. on Learning Representations},
  pages     = {26948-26970},
  year      = {2026}
}

@incollection{tosun2005ADE,
  author    = {Tosun, Meral},
  title     = {{ADE} Surface Singularities, Chambers and Toric Varieties},
  series    = {S{\'e}minaires et Congr{\`e}s},
  volume    = {10},
  pages     = {341-350},
  publisher = {Soc. Math. de France},
  year      = {2005}
}

@article{tjurina,
  author  = {Tyurina, G.N.},
  title   = {Locally Semiuniversal Flat Deformations of
             Isolated Singularities of Complex Spaces},
  journal = {Math. of the USSR-Izvestiya},
  volume  = {3},
  number  = {5},
  pages   = {967-999},
  year    = {1969},
  doi     = {10.1070/IM1969v003n05ABEH000814}
}

@inproceedings{usevich2025identifiability,
  author    = {Usevich, K. and Borsoi, R.
               and D\'erand, C. and Clausel, M.},
  title     = {Identifiability of Deep Polynomial Neural Networks},
  booktitle = {Advances in Neural Information Processing Syst.},
  volume    = {38},
  pages     = {81809-81858},
  year      = {2025},
  doi       = {10.52202/085713-2734}
}

@book{watanabe2009algebraic,
  author    = {Watanabe, S.},
  title     = {Algebraic Geometry and Statistical Learning Theory},
  series    = {Monographs on Applied and
               Computational Math.},
  publisher = {Cambridge Univ. Press},
  year      = {2009}
}

@article{wei2023deep,
  author  = {Wei, S. and Murfet, D. and Gong, M.
             and Li, H. and Gell-Redman, J. and Quella, T.},
  title   = {Deep Learning Is Singular, and That's Good},
  journal = {IEEE Trans. on Neural Networks and Learning Systems},
  volume  = {34},
  number  = {12},
  pages   = {10473-10486},
  year    = {2023},
  doi     = {10.1109/TNNLS.2022.3167409}
}

\end{document}